\documentclass[11pt,a4paper,reqno]{amsart}

\usepackage[T1]{fontenc}
\usepackage[utf8]{inputenc}
\usepackage{lmodern}
\usepackage{microtype}
\usepackage[a4paper,margin=1in]{geometry}
\usepackage{amsmath,amssymb,mathtools}
\usepackage{esint}
\usepackage{enumitem}
\usepackage{xcolor}
\usepackage{graphicx}
\usepackage{float}
\usepackage{comment}
\usepackage{needspace}
\usepackage[hidelinks]{hyperref}
\usepackage[nameinlink,capitalize,noabbrev]{cleveref}
\numberwithin{equation}{section}
\newtheorem{theorem}{Theorem}[section]
\newtheorem{lemma}[theorem]{Lemma}
\newtheorem{example}[theorem]{Example}
\newtheorem{proposition}[theorem]{Proposition}
\newtheorem{corollary}[theorem]{Corollary}
\newtheorem{conjecture}{Conjecture}
\theoremstyle{definition}
\newtheorem{definition}[theorem]{Definition}
\newtheorem{remark}[theorem]{Remark}
\newcommand{\R}{\mathbb R}
\newcommand{\D}{\mathbb D}
\newcommand{\C}{\mathcal{C}}
\renewcommand{\O}{\mathcal{O}}
\newcommand{\Z}{\mathcal{Z}}
\newcommand{\N}{\mathcal{N}}
\newcommand{\SSS}{\mathcal{S}}
\newcommand{\BBS}{\mathbb{S}}
\newcommand{\HH}{\mathcal H}

\newcommand{\A}{\mathcal A}
\newcommand{\m}{\mathfrak m}
\newcommand{\dd}{\,d}
\newcommand{\eps}{\varepsilon}
\newcommand{\HS}{\mathrm{HS}}
\newcommand{\norm}[1]{\lVert #1\rVert}

\renewcommand{\Re}{\operatorname{Re}}
\renewcommand{\Im}{\operatorname{Im}}
\newcommand{\nnradius}{5/4}

\DeclareMathOperator{\trace}{tr}
\DeclareMathOperator{\supp}{supp}


\title[Sharp upper bounds for critical sets of harmonic functions]{Sharp upper bounds for critical sets of harmonic functions}

\author{Ben Foster}
\address{Ben Foster, Department of Mathematics,
Washington University in St. Louis,
St. Louis, MO 63130, USA}
\email{bfoster@wustl.edu}

\author{Josef Greilhuber}
\address{Josef Greilhuber, Department of Mathematics,
Massachusetts Institute of Technology,
Cambridge, MA 02139, USA}
\email{jgreil@mit.edu}

\author{Xumin Jiang}
\address{Xumin Jiang, Department of Mathematics,
Great Bay University, Dongguan 523000, China}
\email{xjiang@gbu.edu.cn}

\author{Zhehui Wang}
\address{Zhehui Wang, Department of Mathematics,
Great Bay University, Dongguan 523000, China}
\email{wangzhehui@gbu.edu.cn}

\begin{document}

\begin{abstract}
Let \(n\ge3\), and let \(u\) be a non-constant real-valued harmonic function in the
ball \(B_2\subset\R^n\). Suppose that
\[\N=\log\frac{\sup_{B_2}|\nabla u|}{\sup_{B_{1}}|\nabla u|}\]
is the doubling index of its gradient. We prove that
\[
   \HH^{n-2}\bigl(\{x\in B_{1}:\nabla u(x)=0\}\bigr)
   \leq C_n\N^2,
\]
where \(C_n\) depends only on \(n\). The exponent \(2\) is optimal. More generally, the same upper bound
holds when each critical point is weighted by the square of the
vanishing order of \(\nabla u\) at that point.
\end{abstract}

\maketitle

\section{Introduction}

It is a classical result that the critical set $\mathcal{C}(u)=\{x: \nabla u(x)=0\}$ of any non-constant harmonic function $u$ has dimension at most $n-2$. Indeed, since \(\C(u)\) is a real-analytic set, it would contain a connected real-analytic hypersurface \(\Sigma\) if its Hausdorff dimension exceeded \(n-2\). On \(\Sigma\), the condition \(\nabla u=0\) implies that \(u\) equals a constant \(c\) and that its normal derivative vanishes. Uniqueness for the Cauchy problem of the Laplace equation and unique continuation then imply \(u\equiv c\) throughout the domain. We are interested in estimating the size of the critical set of a harmonic function in the interior of its domain of definition.

Write \(B(p, r)\) for the open Euclidean ball of radius \(r\) centered
at \(p\) in \(\R^n\), and set \(B_r=B(0, r)\). Denote by \(\HH^k\) the Hausdorff measure of dimension \(k\). In \cite[Section 3, Conjecture 2]{Lin}, Lin posed the following conjecture for singular sets of solutions to elliptic equations.

\begin{conjecture}[Fang-Hua Lin]\label{lfhconj}
Let $n\ge 2$. Assume that \(A\) is a Lipschitz matrix with ellipticity lower bound \(\lambda>0\), and that
\(K_1\) bounds the \(L^\infty\)-norms of the matrix \(A\), the vector-valued function \(b\) and the function \(c\). Let \(u\) be a non-zero solution of
\begin{equation}\label{eq: elliptic PDE}
    \operatorname{div}(A\nabla u)+b\cdot\nabla u+cu=0 \quad\text{ in } B_1\subset\R^n.
    \end{equation}
    Let \(r_0=r_0(n,\lambda,K_1)\in(0,1)\) be the radius in \cite[Theorem 1.3]{Lin}. Suppose that for some constant \(N \geq0\) and every \(p\in B_{1-r_0}\),
\[
 r_0\int_{B(p, r_0)}\langle A\nabla u,\nabla u\rangle\dd x
 \leq N\int_{\partial B(p, r_0)}u^2
        \langle A\nu,\nu\rangle\dd\sigma,
\]
where \(\nu\) is the outward unit normal of \(\partial B(p, r_0)\).
Then
\begin{equation}\label{linupper}
 \HH^{n-2}\bigl(\{x\in B_{\frac12}:u(x)=0,\ \nabla u(x)=0\}\bigr)
 \leq CN^2,
\end{equation}
where \(C\) depends only on \(n,\, \lambda,\, K_1\) and the Lipschitz constant of \(A\).
\end{conjecture}

Note that for elliptic equations where $c\equiv 0$ in \eqref{eq: elliptic PDE}, constant functions are solutions, and we expect to be able to control the size of the (larger) critical set instead of the singular set; we use the notation $\mathcal{CS}(u)$ to denote either the critical set \(\C(u)\) or singular set \(\SSS(u)\) depending on whether or not there is a zeroth order term in the elliptic equation. Han, Hardt and Lin  \cite{HHL} obtained a frequency-dependent bound for the \(\HH^{n-2}\)-measure of $\mathcal{S}(u)$ assuming the coefficients in the PDE are smooth enough. Local finiteness of the \(\HH^{n-2}\)-measure of $\mathcal{C}(u)$ was proved in dimension three by M. Hoffmann-Ostenhof, T. Hoffmann-Ostenhof and Nadirashvili \cite{HON3}, and in all dimensions \(n\geq 3\) by Hardt, M. Hoffmann-Ostenhof, T. Hoffmann-Ostenhof and Nadirashvili \cite{HHHN}. Cheeger, Naber and Valtorta \cite{CNV} studied solutions of second-order divergence-form elliptic equations with Lipschitz leading coefficients. They estimated the \(r\)-neighborhoods of $\mathcal{CS}(u)$. For solutions with frequency at most \(N\), they proved that for every \(\varepsilon>0\) the local volume of each such neighborhood is bounded by \(Cr^{2-\varepsilon}\), where \(C\) depends only on \(n\), \(N\), \(\varepsilon\), and the coefficient bounds. Naber and Valtorta \cite{NV} subsequently improved the exponent from \(2-\varepsilon\) to the sharp value \(2\) in both cases via a quantitative Minkowski estimate that implies $\mathcal{H}^{n-2}(\mathcal{CS}(u)\cap B_{1/2})\le C^{N^2}$, where \(C\) depends only on \(n\) and bounds on the coefficients -- Lipschitz in the leading order, uniform for lower order coefficients. In the special case of $u$ being a harmonic polynomial of degree $N$, Hardt and Simon showed in \cite{HardtSimon} that $\mathcal{H}^{n-2}(\mathcal{C}(u)\cap B_{1/2})\le C_n N^2$.

In dimension $n=2$, Han \cite[Theorem 3.4]{Han} proved that the
number of critical points of a non-constant harmonic function \(u\) in
\(B_{\frac12}\) is bounded by a universal constant times the Almgren frequency
of \(u-u(0)\) on a larger disk.
His proof counts the zeros of the holomorphic function \(u_{x_1}-i u_{x_2}\) with multiplicity, so the same bound holds for the
sum of the vanishing orders of \(\nabla u\) at these critical points.

For a non-constant real harmonic function \(u\) in \(B_2\), let \(\N_u\) denote the doubling index of \(\nabla u\)
in \(B_{1}\), given by
\begin{equation}\label{eq:def_doubling}
 \N_u=\log\frac{\sup_{B_2}|\nabla u|}{\sup_{B_{1}}|\nabla u|}. 
\end{equation}
If no confusion arises, we drop the subscript $u$ and simply write $\N$. We are interested in the special case of Conjecture \ref{lfhconj} where the partial differential operator is the Euclidean Laplacian.

\begin{conjecture}\label{lfhconjhar}
Let \(n\geq 3\) and let \(u\) be a non-constant real harmonic function
in \(B_2\). There is a dimensional constant
\(C_n\) such that
\begin{equation}\label{harupper}
 \HH^{n-2}\bigl(\C(u)\cap B_{1}\bigr)\leq C_n\N^2.
\end{equation}
\end{conjecture}

This formulation can be found in \cite{LogunovMalinnikova2017}.  The first and second authors, together with Malinnikova and Nazarov \cite{FGMN}, proved a polynomial upper bound for the size of the critical set of harmonic functions in unpublished work. Very recently, Shen and Zhuge \cite[Theorem 1.1]{ShenZhuge} proved the near-quadratic bound
\[
  \HH^{n-2}\bigl(\C(u)\cap B_{1}\bigr)
  \leq C_n\N^2\log^2(2+\N).
\]
Their estimate also holds when the critical set is weighted by the vanishing order of \(\nabla u\). {In unpublished work, Wang and Zhu \cite{wangzhu} proved that there are constants \(C_n>0\) and \(\varepsilon_n\in(0,1)\) depending only on \(n\), such that
\[
\mathcal{H}^{n-2}\bigl(\mathcal{C}(u)\cap B_{1}\bigr)
\leq C_n\mathcal{D}^2
     \bigl(\log(2+\mathcal{D})\bigr)^{1-\varepsilon_n}
\]
under the doubling assumption
\[
\sup_{B_{2r}(x)\subset B_2}
\log_{4}
\frac{\fint_{B_{2r}(x)} |u-u(x)|^2}
     {\fint_{B_r(x)} |u-u(x)|^2}
\leq \mathcal{D}.
\]
}

\begin{definition}
Let \(u\) be a non-constant real-valued harmonic function in a connected open set in $\R^n$. For \(p\in\C(u)\), define
\[\O(u)(p)=\min\{s\in \mathbb{N}_+:D^s(\nabla u)(p)\ne0\}.\]
 For \(s\in \mathbb{N}_+\), define \[\Z_s(u)=\{p\in\C(u):\O(u)(p)=s\}.\]
When \(u\) is clear from the context, we write \(\Z_s\) for \(\Z_s(u)\).
\end{definition}
This is the degree of the first non-zero term of the Taylor expansion of \(\nabla u\) 
at \(p\), which is finite by the analyticity of harmonic functions. The vanishing order of
\(u-u(p)\) at \(p\) is \(\O(u)(p)+1\). Our main theorem settles Lin's conjecture in the harmonic case:

\begin{theorem}\label{thm:main_quadratic}
Let \(n\geq3\) and let \(u\) be a non-constant real-valued harmonic function in
\(B_2\subset\R^n\). There is a constant
\(C_n\), depending only on \(n\), such that
\begin{equation}\label{eq:main}
 \int_{\C(u)\cap B_{1}}\O(u)^2 \dd\HH^{n-2}
 \leq C_n\N^2.
\end{equation}
In particular, \[\HH^{n-2}(\C(u)\cap B_{1})\leq C_n\N^2.\]
\end{theorem}

\begin{remark}
The quadratic weight \(\mathcal{O}(u)^2\) in Theorem \ref{thm:main_quadratic} is the intersection
multiplicity at the origin of the two complexified derivatives of
the transverse model \(\operatorname{Re}(z^{s+1})\) from Corollary \ref{cor: hhp form}. Hardt, M. Hoffmann-Ostenhof, T. Hoffmann-Ostenhof and Nadirashvili \cite[Section 4]{HHHN} used this multiplicity to bound the number of critical points on nearby slices. Similarly, Han \cite{Han04,Han} used this multiplicity to obtain a quadratic frequency bound for the critical points of the
complexification of a planar harmonic function in \(\mathbb C^2\). For real critical points, he obtained a linear frequency bound by counting the zeros of \(u_{x_1}-iu_{x_2}\)
with multiplicity \cite[Theorem 3.4]{Han}. The first author showed in \cite{Foster2D} that the sharp bound for the \emph{effective critical set} of harmonic functions (introduced in \cite{CNV}) is quadratic in the doubling index, rather than linear, in the case $n=2$, with the proof showing that critical points of higher multiplicity $s$ gave contributions like $s^2$ to this bound.
\end{remark}

\begin{remark}
If $\mathcal N$ is sufficiently small, $\mathcal C(u) \cap B_1 = \varnothing$, so for the sake of simplicity, we replace $\mathcal N$ by $1 + \mathcal N$ in most arguments of this article and remove the additive constant at the very end.
\end{remark}

To prove \Cref{thm:main_quadratic}, we construct an auxiliary expression involving the logarithm of the norm of $\nabla u$. Without loss of generality, assume $\|\nabla u \|_{L^\infty(B_2)} = 1$. Choose a smooth cutoff $\chi$ supported in $B_{7/4}$, with $\chi \equiv 1$ on $B_{3/2}$ and write $f = \chi \log|\nabla u|$. As a consequence of the Remez inequality for harmonic functions, $f \in L^p(\mathbb R^n)$ for every $p \in (1,\infty)$ and $\|f\|_{L^p(\mathbb R^n)} \leq C_{n,p}(1 + \mathcal N)$.

Recall the definition of the \emph{half-Laplacian} $(-\Delta)^{\frac12}$,
\begin{align*}
    (-\Delta)^{\frac12} f = \mathcal F^{-1}(|\!\cdot\!| \mathcal F f).
\end{align*}
Initially defined for \(f\in C_c^\infty(\mathbb R^n)\), the half-Laplacian extends by duality to a continuous linear operator
\begin{align*}
(-\Delta)^{\frac12}:L^2(\mathbb R^n)\to\mathcal S'(\mathbb R^n).    
\end{align*}
 One can show that the expression 
\begin{align*}
    \mathcal B(f,g) = ((-\Delta)^{\frac12} \bar f)((-\Delta)^{\frac12} g) - \nabla \bar f \cdot \nabla g
\end{align*}
extends to a bounded sesquilinear form $\mathcal B: L^2(\mathbb R^n) \times L^2(\mathbb R^n) \to \mathcal D'(\mathbb R^n)$.

This allows us to make sense, given $C > 0$, of the formal expression
\begin{align*}
    P = (C(1+\mathcal N) - (-\Delta)^{\frac12} f)^2 - |\nabla f|^2 - \Delta f
\end{align*}
as a distribution on $\mathbb R^n$. It turns out that if $C$ is large enough depending on the dimension, $P$ is not only a distribution, but in fact $P$ restricts to a nonnegative measure on $B_{5/4}$.

\begin{theorem}
    \label{thm:main_Radon_measure}
    Let $\chi \in C^\infty_c(B_{7/4})$ with \(0\le\chi\le 1\) and $\chi \equiv 1$ on $B_{3/2}$. Let $u$ be a harmonic function in $B_2$ with $\|\nabla u\|_{L^\infty(B_2)} = 1$. Write $f = \chi \log|\nabla u|$. There exist constants $C, \tilde C > 0$, depending only on the dimension, such that
    \begin{align}
    \label{eq:intro_definition_P_rigorous}
        P = C^2(1+\mathcal N)^2 - 2 C(1+\mathcal N) (-\Delta)^{\frac12} f + \mathcal B(f,f) - \Delta f
    \end{align}
    restricts to a nonnegative Radon measure on $B_{\nnradius}$, and $P(B_{1}) \leq \tilde C (1 + \mathcal N)^2$.
\end{theorem}

The following observation on the behavior of $P$ near $(n-2)$-dimensional components of the critical set immediately implies a version of \Cref{thm:main_quadratic} with weight $\mathcal O(u)$ instead of $\mathcal O(u)^2$:

\begin{proposition}
    \label{thm:P_restricted_to_C_lower_bound}
    There exists an absolute constant $c > 0$ such that for all $s \geq 1$,
    \begin{align*}
        P|_{\mathcal Z_s \cap B_1} \geq c \, s \, d\mathcal H^{n-2}|_{\mathcal Z_s \cap B_1}.
    \end{align*}
\end{proposition}
A more involved computation lets us obtain a full description of the measure $P$ restricted to the smooth $(n-2)$-dimensional part of $\mathcal C(u)$. Recall that each stratum $\mathcal Z_s$ of $\mathcal C(u)$ can be covered, up to a set of $\mathcal H^{n-2}$-measure zero, by a smooth real-analytic $(n-2)$-manifold $\tilde {\mathcal Z}_s$.

\begin{proposition}
    \label{thm:P_restricted_to_C}
    For all $s \geq 1$, on a set $\tilde{\mathcal Z}_s \subseteq \mathcal Z_s$ with $\mathcal H^{n-2}(\mathcal Z_s \setminus \tilde{\mathcal Z}_s) = 0$,
    \begin{align*}
        P|_{\tilde{\mathcal Z}_s \cap B_1} = (4\pi \log(2) s^2 - 2 \pi s) \, d\mathcal H^{n-2}|_{\tilde{\mathcal Z}_s \cap B_1}.
    \end{align*}
\end{proposition}

Together with the bounds on $P(B_{1})$, this implies \Cref{thm:main_quadratic}.

\begin{remark}
    \Cref{thm:main_quadratic} extends readily to harmonic functions with respect to a real-analytic metric $g$ on $B_4$, with the constant now depending on $n$ and the radius of convergence of the power series of $g$. We briefly discuss this extension in \Cref{sec:real_analytic}. The construction of the measure $P$ and the computation of its restriction to the smooth $(n-2)$-dimensional part of $\mathcal C(u)$ can be carried out in the smooth category as well, but the proof of positivity of $P$ seems to fail.
\end{remark}

\subsection*{Sharpness of the quadratic bound}

To show that the bounds of \Cref{thm:main_quadratic} are sharp up to the multiplicative constant, two examples suffice.

\begin{example}
For an integer \(m\geq5\) and \(n\geq3\), set
\[
 u_m(x)=e^{\sqrt{2}mx_3}\cos(mx_1)\cos(mx_2).
\]
Note that \(u_m\) is harmonic. By a direct calculation, we have \(\N_{u_m}=\sqrt{2}m\), and its critical set is a union of $(n-2)$-planes arranged along certain lattice points
\[
  \C(u_m)
  = \bigcup_{(j,k)\in\mathbb Z^2}
    \left\{x\in\R^n \,\middle|\,
      x_1=\frac{(j+\tfrac12)\pi}{m},\quad
      x_2=\frac{(k+\tfrac12)\pi}{m}
    \right\}.
\]
Moreover, 
\[
  \HH^{n-2}\bigl(\C(u_m)\cap B_{1}\bigr)
  \geq c_n m^2
  = \frac{c_n}{2}\N_{u_m}^2,
\]
where \(c_n\) is a constant depending only on \(n\).
This shows that the quadratic dependence on \(\N\) in Theorem \ref{thm:main_quadratic} is sharp.
\end{example}
\begin{example}
The exponent \(2\) in the weight \(\O(u)^2\) of Theorem \ref{thm:main_quadratic} is also sharp. For 
\(v_m(x)=\operatorname{Re}(x_1+ix_2)^{m+1}\), we have
\[
\N_{v_m}=m\log 2, \qquad \C(v_m)=\Pi:=\{x\in\R^n:x_1=x_2=0\}.
\]
Moreover,
\(\O(v_m)(p)=m\) at every \(p\in\Pi\), so \(\Z_m(v_m)=\Pi\)
and \(\Z_s(v_m)=\varnothing\) for \(s\neq m\). Assuming the right hand side in  \Cref{thm:main_quadratic} remains on the order of $\mathcal N^2$, clearly no weight growing faster than $\O(u)^2$ is admissible.
\end{example}

The following example, which seems to be not well known, shows that the set of harmonic functions whose critical set is of length $\gtrsim \mathcal N$ exhibits considerable flexibility.

\begin{example}
    Let $\gamma: \mathbb S^1 \to \mathbb R^3$ be a curve with components consisting of trigonometric polynomials of degree $d$, e.g.\ the curve 
    \begin{align*}
        \gamma_{a,b}(t) = \left( \cos(a t)(2 + \cos(b t)), \sin(at)(2 + \cos(b t)), \sin(bt)\right),
    \end{align*}
    which has degree $d=a+b$ and parametrizes a torus knot of slope $a/b$ if $\gcd(a,b) = 1$. The space of harmonic polynomials of degree at most $N$ has dimension $\gtrsim N^2$. Each such harmonic polynomial restricts to a trigonometric polynomial of degree at most $dN$. By a dimension count, there exists a non-constant harmonic polynomial $u$ of degree $\lesssim d$, and hence of doubling index $\mathcal N_u \lesssim d$, whose gradient vanishes on $\gamma$. Already the example of $\gamma_{a,b}$ shows that $\mathcal H^{1}(\gamma(\mathbb S^1)) \gtrsim d$ is possible.
\end{example}

It seems to be an interesting question whether harmonic functions $u$ with critical set of nearly maximal length exhibit stronger rigidity properties.

\subsection*{Organization of the paper}
In \Cref{sec:sketch}, we briefly sketch the entire proof of \Cref{thm:main_quadratic}. \Cref{sec:preliminaries} contains a discussion of the relevant prerequisites, including the Remez inequality for harmonic functions, the extension of harmonic functions to complex Euclidean space, the stratification of the critical set and finally various useful properties of the half-Laplacian and its inverse. \Cref{sec:nonnegativity} contains the proof of \Cref{thm:main_Radon_measure}. \Cref{sec:shortcut} contains the short proof of \Cref{thm:P_restricted_to_C_lower_bound}, providing a less technical route to a slightly weaker version of \Cref{thm:main_quadratic}. In \Cref{sec:computation_restricted_measure}, we compute the restriction of the measure $P$ of \Cref{thm:main_Radon_measure} to the smooth part of $\mathcal Z_s$, thus establishing \Cref{thm:P_restricted_to_C} and our main result, \Cref{thm:main_quadratic}. In Section 7, we outline the extension of our results to harmonic functions with respect to real-analytic metrics.

\subsection*{Acknowledgments}
The authors are very grateful to Eugenia Malinnikova for many helpful discussions during the preparation of this manuscript. BF received partial support through an AMS-Simons travel grant. BF and JG completed part of the preparation of this manuscript while visiting Stanford University, with the trip supported through NSF grant DMS-2247185. XJ is partially supported by Guangdong Basic and Applied Basic Research Foundation (Grant No. 2024A1515140083), Guangdong Provincial Project (Grant No. 2024QN11X020), and NSFC Grant 12571211. ZW is partially supported by NSFC Grant 12401247 and Guangdong Basic and Applied Basic Research Foundation (Grant No.\,{2025A1515140243}).

\subsection*{AI disclosure}
The authors used ChatGPT 5.6, 6.0 and 6.2 to explore intermediate arguments, carry out model calculations, and examine proposed proofs for gaps. The authors
directed these discussions and critically evaluated the suggestions.
The argument developed in these discussions initially produced a non-sharp upper bound. After several months of further discussion and refinement, the authors ultimately arrived at the sharp quadratic bound proved here. The authors then put in substantial effort simplifying and streamlining the arguments into the current form presented in this paper. The authors have verified and validated all parts of this paper and take responsibility for its mathematical content. This article was written in its entirety by the authors, with light editing assistance by ChatGPT 6.2.

\subsection*{Notation}
Throughout, we use the convention \(\log 0=-\infty\).
For a real matrix \(M\), \(\norm{M}_{\HS}\) is the Hilbert--Schmidt norm and \(\sigma_j(M)\) is the \(j\)-th singular value
in decreasing order \(\sigma_1(M)\ge \sigma_2(M)\ge\cdots\). 
All harmonic functions are real-valued. We write $c_{a,b,\cdots},C_{a, b,\cdots}$ for constants depending only on $a, b, \cdots$, which may change from line to line, and $K_{a,b,\cdots}, k_{a,b,\cdots}$ for constants which may depend on context, but do not change line by line. The notation $A \gtrsim_{a,b,\cdots} B$ is equivalent to $A \geq C_{a,b,\cdots} \, B$. We say \(\varphi\in C_c^\infty(B_r)\) if \(\varphi\in C^\infty(\R^n)\) and \(\supp \varphi\subset B_r\).

\section{Sketch of the proof}
\label{sec:sketch}

In the following pages, we briefly sketch the proof. We begin by describing its large-scale structure, which relies on the construction of a Radon measure $P$ from $\log|\nabla u|$ with the property that $P|_{\mathcal Z_s\cap B_1} \gtrsim d\mathcal H^{n-2}|_{\mathcal Z_s\cap B_1}$. This is followed by a discussion of the proof of the nonnegativity of $P$, which constitutes the heart of the argument. Next, we demonstrate why the lower bound $P|_{\mathcal Z_s\cap B_1} \gtrsim d\mathcal H^{n-2}|_{\mathcal Z_s\cap B_1}$ should hold. Finally, we outline the precise computation of $P|_{\mathcal Z_s}$.

\subsection{Architecture of the proof.} {Without loss of generality, assume $\|\nabla u \|_{L^\infty(B_2)} = 1$.} Fix a nonnegative bump function $\chi$ with $\chi \equiv 1$ on $B_{3/2}$ and $\supp \chi \subseteq B_{7/4}$, and write $f = \chi \log |\nabla u|$. It is well known that $|\nabla u|$ satisfies a Remez-type inequality for the size of its sublevel sets, which in particular implies
\begin{align}
    \label{eq:intro_Remez_Lp}
    \| f \|_{L^p(\mathbb R^n)} \lesssim_{n,p} 1 + \mathcal N.
\end{align}
The doubling index enters the proof only via \eqref{eq:intro_Remez_Lp}. Indeed, in the statement of \Cref{thm:main_quadratic}, the quantity $\mathcal N$ could be replaced by $\|f\|_{L^{n+1}(\mathbb R^n)}$, assuming $u$ is normalized by $\|\nabla u\|_{L^\infty(B_2)} = 1$.

The proof rests on the following remarkable observation: For a large enough dimensional constant $C$, the expression 
\begin{align}
    \label{eq:intro_P_def_informal}
    P = (C \mathcal (1+\mathcal N) - (-\Delta)^{\frac12} f)^2 - |\nabla f|^2 - \Delta f,
\end{align}
when interpreted correctly, is not only well-defined as a tempered distribution on $\mathbb R^n$, but in fact restricts to a nonnegative Radon measure on $B_{5/4}$. Furthermore, 
\begin{align}
    \label{eq:intro_P_restricted}
    P |_{\tilde{\mathcal Z_s}\cap B_1} = (4 \pi (\log 2) s^2 - 2 \pi s) \, d \mathcal H^{n-2}|_{\tilde{\mathcal Z_s}\cap B_1}
\end{align}
on each stratum $\tilde{\mathcal Z_s} \subseteq \mathcal C(u)$.

To rigorously make sense of $P$ as a distribution, it suffices to show that $((-\Delta)^{\frac12} g)^2 - |\nabla g|^2$ is a well-defined distribution for any $g \in L^2(\mathbb \R^n)$ and define
\begin{align}
    \label{eq:intro_P_def}
    P := C^2 (1+\mathcal N)^2 - 2 C (1+\mathcal N) (-\Delta)^{\frac12} f + ((-\Delta)^{\frac12} f)^2 - |\nabla f|^2 - \Delta f.
\end{align}

The main theorem follows quickly. Fix a {nonnegative} test function $\varphi \in C^\infty_c(B_{\nnradius})$ with $\varphi \equiv 1$ on $B_1$. On the one hand, nonnegativity of $P$ in $B_{\nnradius}$ and \eqref{eq:intro_P_restricted} yield
\begin{align*}
    \sum_{s \geq 1} s^2 \mathcal H^{n-2}(\mathcal Z_s \cap B_1) \lesssim \left\langle P, \varphi \right\rangle.
\end{align*}
On the other hand, one can prove that for any $g \in L^2(\mathbb R^n)$,
\begin{align*}
    \left|\left\langle |(-\Delta)^{\frac12} g|^2 - |\nabla g|^2, \varphi \right\rangle \right| \lesssim_{n,\varphi} \|g\|_{L^2}^2.
\end{align*}
Passing the self-adjoint operators $(-\Delta)^{\frac12}$ and $\Delta$ onto the test function $\varphi$ controls the terms $\left\langle (-\Delta)^{\frac12} g, \varphi \right\rangle$ and $\left\langle \Delta g, \varphi \right\rangle$ by $\|g\|_{L^2}$. We have now controlled each term in \eqref{eq:intro_P_def}, and we deduce the bound
\begin{align*}
    \left\langle P, \varphi \right\rangle \lesssim_{n,\varphi} (1 + \mathcal N)^2 + (1 + \mathcal N) \|f\|_{L^2} + \|f\|_{L^2}^2.
\end{align*}
Together with the Remez type inequality \eqref{eq:intro_Remez_Lp}, this implies \Cref{thm:main_quadratic}.

The remaining work consists of two largely independent pieces. It remains to show $P$ is indeed nonnegative, and that $P|_{\mathcal Z_s\cap B_1}$ is given by \eqref{eq:intro_P_restricted}.

\subsection{Nonnegativity of the measure \texorpdfstring{$P$}{P}} 

To show $P$ is nonnegative, we proceed by regularizing $f$ in the following way: For $\varepsilon\in (0, 1]$, we replace $\nabla u$ by the vector $W_\varepsilon = (\nabla u, \varepsilon) \in \mathbb R^{n+1}$ and write
\begin{align*}
    f_\varepsilon &= \chi \log |W_\varepsilon|, \\
    S_\varepsilon &= W_\varepsilon / |W_\varepsilon|.
\end{align*}
Thus, $f_\varepsilon \in C^\infty(\mathbb R^n,\mathbb R)$ and $S_\varepsilon \in C^\infty({B_2}, \mathbb R^{n+1})$, and $S_\varepsilon$ takes its values in $\mathbb S^n \subset \mathbb R^{n+1}$. We will prove that, with this regularization,
\begin{align}
    \label{eq:intro_crucial_inequality}
    (C_n (1 + \mathcal N) - (-\Delta)^{\frac12} f_\varepsilon)^2 \geq |\nabla f_\varepsilon|^2 + \Delta f_\varepsilon,
\end{align}
pointwise on {\(B_{5/4}\)}.

This is achieved by comparing each side of this inequality with a different way of measuring the size of the derivative matrix $D S_\varepsilon$. For a general $m \times n$ matrix $H$, we consider the \emph{Hilbert--Schmidt} norm $\| H \|_{HS}$, defined by $\| H \|_{HS}^2 = \trace(H^T H)$, and the norm $\mathfrak m(H)$ defined by
\begin{align}
    \label{eq:intro_def_m}
    \m(H) &= \frac{1}{d_n} \int_{\mathbb S^{n-1}} |H \theta| \, d\theta, \text{ where }d_n = \int_{\mathbb S^{n-1}} |\theta_1| \, d\theta.
\end{align}
It is easily seen that the choice of normalization ensures that $m(H) \geq \|H\|_{HS}$, with equality if and only if $H$ has rank at most one.

An involved argument, relying on the extension of $\nabla u$ to complex space, shows the bound
\begin{align}
    \label{eq:intro_Hopf}
    - (-\Delta)^{\frac12} f_\varepsilon \geq \mathfrak m(DS_\varepsilon) - C_n (1 + \mathcal N),
\end{align}
holds pointwise on $B_{\nnradius}$. This argument constitutes the analytic heart of the proof, and is briefly sketched below. 

On the other hand, a straightforward computation, using that $W_\varepsilon = e^{f_\varepsilon} S_\varepsilon$ has harmonic components and that $|S_\varepsilon| \equiv 1$, yields the (also pointwise) identity
\begin{align}
    \label{eq:intro_Bochner}
    \| DS_\varepsilon \|_{HS}^2 = \Delta f_\varepsilon + |\nabla f_\varepsilon|^2.
\end{align}
Combining \eqref{eq:intro_Hopf} and \eqref{eq:intro_Bochner} with the inequality $\mathfrak m(DS_\varepsilon)^2 - \|DS_\varepsilon\|_{HS}^2 \geq 0$ yields
\begin{align}
    \label{eq:intro_lower_bound}
    P_\varepsilon := (C(1+\mathcal N) - (-\Delta)^{\frac12} f_\varepsilon)^2 - |\nabla f_\varepsilon|^2 - \Delta f_\varepsilon \geq \mathfrak m(DS_\varepsilon)^2 - \|DS_\varepsilon\|_{HS}^2 \geq 0,
\end{align}
on $B_{\nnradius}$. Since $P_\varepsilon \to P$ in the sense of distributions, this shows $P$ is represented by a nonnegative Radon measure on $B_{\nnradius}$. 

\subsubsection{The half-Laplacian enters.}

The proof of inequality \eqref{eq:intro_Hopf} rests on the fact that for any point $x \in B_{5/4}$ and unit direction $\theta \in \mathbb S^{n-1}$, the function $t \mapsto \nabla u(x + t \theta)$ extends analytically from the interval $[-\frac14,\frac14]$ to the disk $\mathbb D_{\frac14} \subseteq \mathbb C$, with $|\nabla u(x + z \theta)| \leq C \|\nabla u\|_{L^\infty(B_2)}$ for a dimensional constant $C$. Clearly, $W_\varepsilon = (\nabla u, \varepsilon)$ extends in the same way.

Fix $x \in B_{5/4}$ and $\theta \in \mathbb S^{n-1}$. We build a holomorphic function $h(z)$ recreating the first-order behavior of $W_\varepsilon$ in the direction $\theta$, by projecting the vector-valued function $W_\varepsilon(x + z \theta)$ onto a one-dimensional complex line. For any vector $\omega = \alpha + i \beta \in \mathbb C^{n+1}$ with orthonormal $\alpha,\beta \in \mathbb R^{n+1}$,
\begin{align*}
    |\omega \cdot W_\varepsilon(x)| \leq |W_\varepsilon(x)| \text{ and } |\omega \cdot \partial_s|_{s=0} W_\varepsilon(x + is \theta)| \leq |\partial_s|_{s=0} W_\varepsilon(x+is\theta)|.
\end{align*}
Equality holds if $\omega = S_\varepsilon(x) - i \tau$, where $\tau$ is a unit vector such that
$DS_\varepsilon(x)\theta=|DS_\varepsilon(x)\theta|\tau$ and $\tau\perp S_\varepsilon(x)$, and define
the holomorphic function
\[
h(z)=W_\varepsilon(x+z\theta)\cdot
\bigl(S_\varepsilon(x)-i\tau\bigr).
\]
Now, $L = \log|h(z)|$ is subharmonic on $\mathbb D_{\frac14}$, and
\begin{align}
    L(t) &\leq \log|W_\varepsilon(x + t\theta)| = f_\varepsilon(x + t\theta), \\
    L(0) &= \log|W_\varepsilon(x)| = f_\varepsilon(x), \\
    L\left(\tfrac14 e^{i\theta}\right) &\leq \log C.
\end{align}
Let $V$ denote the harmonic function on $\mathbb D_{\frac14} \cap \{\Im(z) > 0\}$ with $V(t) = f_\varepsilon(x + t\theta)$ on $[-\frac14,\frac14]$ and $V(\frac14 e^{i\theta}) = \log C$ for $\theta \in (0,\pi)$. Then $L \leq V$ on the boundary of the upper half-disk, with equality attained at $0$, so the Hopf lemma implies
\begin{align*}
    \partial_y|_{y=0} L(iy) \leq \partial_y|_{y=0} V(iy).
\end{align*}
A direct computation shows that $\partial_y|_{y=0} L(iy) = |DS_\varepsilon \theta|$. On the other hand, one can compare the barrier function $V$ with the Poisson extension $U(t + is)$ of $f_\varepsilon(x + t\theta)$ -- note that the boundary values of these harmonic functions agree on $[-\frac14,\frac14]$ -- and show that
\begin{align}
    \label{eq:intro_line_estimate}
    \partial_y|_{y=0} V(iy) \leq \partial_y|_{y=0} \, U(iy) + C {\left(1+\int_{\mathbb R} |f_\varepsilon(x+t\theta)| dt\right).}
\end{align}
The expression $-\partial_y|_{y=0} \, U(iy)$ is precisely Caffarelli--Silvestre's definition of the one-dimensional half-Laplacian of the function $f_\varepsilon(x + t\theta)$ (see \cite{Luis2}), evaluated at $t=0$. Writing $g_{x,\theta}(t) = g(x+t\theta)$,
\begin{align*}
    |DS_\varepsilon \theta| \leq {-((-\Delta)^{\frac12}_{\R} (f_\varepsilon)_{x,\theta})(0)} + C \left(1+\int_{\mathbb R} |f_\varepsilon(x+t\theta)| dt\right),
\end{align*}
Here, \((-\Delta)_{\mathbb R}^{\frac12}\) denotes the one-dimensional
half-Laplacian. It is well known that
\begin{align*}
    (-\Delta)^{\frac12} g(x) = \frac{1}{d_n} \int_{\mathbb S^{n-1}} {((-\Delta)^{\frac12}_{\R} g_{x,\theta})(0)} \, d\theta.
\end{align*}
Hence, averaging \eqref{eq:intro_line_estimate} yields
\begin{align*}
    \mathfrak{m}(DS_\varepsilon(x)) &\leq -(-\Delta)^{\frac12} f_\varepsilon(x) + C\left(1+ \frac{1}{d_n} \int_{\mathbb S^{n-1}} \int_{\mathbb R} |f_\varepsilon(x + t\theta)| dt d\theta\right)  \\
    &\leq -(-\Delta)^{\frac12} f_\varepsilon(x) + C\left(1+ \int_{\mathbb R^{n}} |y|^{1-n} |f_\varepsilon(x + y)| dy\right).
\end{align*}
The integral on the right hand side can be estimated by $C_n \|f_\varepsilon\|_{L^{n+1}(\mathbb R^n)}$ via H\"older's inequality, yielding
\begin{align}
    \label{eq:intro_Hopf_Lp}
    - (-\Delta)^{\frac12} f_\varepsilon \geq \mathfrak m(DS_\varepsilon) - C_n(1+ \|f_\varepsilon\|_{L^{n+1}(\mathbb R^n)}),
\end{align}
and \eqref{eq:intro_Hopf} immediately follows since $\|f_\varepsilon\|_{L^{n+1}(\mathbb R^n)} \leq C_n (1+\mathcal N)$ by \eqref{eq:intro_Remez_Lp}.

\subsection{Shortcut to the main result: linear weights on the critical set}

The computation of the restricted measure $dP|_{\mathcal Z_s}$ is fairly involved. To obtain bounds on the size of the critical set, it suffices to bound $dP|_{\mathcal Z_s}$ from below by $d\mathcal H^{n-2}|_{\mathcal Z_s}$.

This can be done by sharpening the inequality $\mathfrak m(H) \geq \|H\|_{HS}$, used to establish nonnegativity of $P$, to the stability inequality
\begin{align}
    \label{eq:intro_linalg_stable}
    \mathfrak m(H)^2 - \|H\|_{HS}^2 \geq k \sum_{j=2}^n \sigma_j(H)^2.
\end{align}
Here, $\sigma_1(H) \geq \sigma_2(H) \geq \ldots \geq \sigma_n(H)$ are the singular values of $H$, ordered in decreasing size, and $k$ is an absolute constant (one can take $k = \frac{\pi^2}{8}-1$).

A limiting argument of topological flavor, which we briefly sketch below, shows that
\begin{align}
    \label{eq:intro_liminf_linear}
    \liminf_{\varepsilon \to 0} \int_{B_1} \sigma_2(DS_\varepsilon)^2 \geq \pi \sum_{s \geq 1} s \mathcal H^{n-2}(\mathcal Z_s \cap B_1).
\end{align}
After this inequality has been established, \Cref{thm:P_restricted_to_C_lower_bound} quickly follows: by \eqref{eq:intro_lower_bound}, the expression $P_\varepsilon$ is bounded below by $\mathfrak m(H)^2 - \|H\|_{HS}^2$, which is in turn controlled from below by $\sigma_2(DS_\varepsilon)^2$, via \eqref{eq:intro_linalg_stable}. Thus,
\begin{align*}
    \left\langle P, \varphi \right\rangle = \lim_{\varepsilon \to 0} \left\langle P_\varepsilon, \varphi \right\rangle \geq k   \liminf_{\varepsilon \to 0} \int_{B_1} \sigma_2(DS_\varepsilon)^2 \geq k \pi \sum_{s \geq 1} s \mathcal H^{n-2}(\mathcal Z_s \cap B_1),
\end{align*}
providing an alternate route to the proof of Lin's conjecture, via the slightly weaker inequality
\begin{align*}
    \sum_{s \geq 1} s \mathcal H^{n-2}(\mathcal Z_s \cap B_1) \lesssim_n (1+\mathcal N)^2.
\end{align*}

\subsubsection{Lower bounds for $P$.} 

Recall that, up to strictly lower-dimensional components and singular loci, $\mathcal Z_s$ consists of a smooth, real-analytic submanifold of dimension $n-2$. It suffices to check the localized form of \eqref{eq:intro_liminf_linear} on a neighborhood of a point $p$ in the smooth locus.

Let $Y \subseteq \mathcal Z_s$ be a relatively open neighborhood of $p$ in $\mathcal Z_s$, parametrized by $\phi: U \to \mathbb R^n (\supset Y)$. Let $\rho > 0$ be small enough such that the tubular neighborhood theorem yields $\Phi:U \times \mathbb D_\rho \to \R^n$ with $\Phi(y,0) = \phi(y)$ and such that $\Phi_y := \Phi(y,\cdot)$ is an isometry from $\mathbb D_\rho$ onto its image for each $y \in U$. Fix \(y\in U\) and write \(q=\phi(y)\). In a suitable orthonormal basis, we have
\[
\nabla u(\Phi_y(z))
=c_q (s+1)\bigl(\Re(z^s), \Im(z^s),0,\ldots,0\bigr)
+O(|z|^{s+1}),
\]
where \(c_q>0\).
This implies
\[
S_\varepsilon(\Phi_y(z))
=
\frac{
\bigl((s+1)c_q\Re(z^s),\,(s+1)c_q\Im(z^s),\,0,\ldots,0,\,\varepsilon\bigr)
+O(|z|^{s+1})
}{
\sqrt{\varepsilon^2+(s+1)^2c_q^2|z|^{2s}+O(|z|^{2s+1})}
}.
\]
Set  \(\lambda(\varepsilon)=\varepsilon^{1/s}((s+1)c_q)^{-1/s}\) and \(z=\lambda(\varepsilon)\zeta\). This suggests to introduce the blow-up limit
\begin{align*}
    Q_{s,\varepsilon}(\zeta) = S_\varepsilon(\Phi_y( \lambda(\varepsilon) \zeta)),
\end{align*}
which can be shown to converge, together with its first derivatives, uniformly on compact subsets of $\mathbb C$ to 
\begin{align*}
    Q_{s}(\zeta) = \left( \Re(\zeta^s), \Im(\zeta^s), 0, \ldots, 0,1\right)/\sqrt{1+|\zeta|^{2s}}
\end{align*}
By the variational characterization of $\sigma_2$, we have 
\[
\sigma_2\!\left(DS_\varepsilon(\Phi_y(\lambda(\varepsilon)\zeta))\right)
\ge \frac{1}{\lambda(\varepsilon)}
\sigma_2\!\left(DQ_{s,\varepsilon}(\zeta)\right).
\]
Thus,
\begin{align*}
    \liminf_{\varepsilon \to 0} \int_{\mathbb D_{\rho}} \sigma_2(DS_\varepsilon(\Phi_y(z)))^2 dz &\geq \liminf_{\varepsilon \to 0} \int_{\mathbb D_{\rho/\lambda(\varepsilon)}} \sigma_2(DQ_{s,\varepsilon}(\zeta))^2 d\zeta \ge\int_{\mathbb C} \sigma_2(DQ_s(\zeta))^2 d\zeta = \pi s.
\end{align*}
The last equality follows from a direct computation, done in \Cref{lem:model_calculation_singular_values} in the main text.

Perhaps more interesting is the following motivation for why this quantity \emph{should be} linear in $s$: The map $Q_{s}: \mathbb R^2 \to \mathbb S^{n}$ takes its values in the $2$-dimensional sphere $\mathbb S^n \cap \mathrm{span}(e_1,e_2,e_{n+1}) \cong \mathbb S^2$. It sweeps out the area of the upper hemisphere in $\mathbb S^2$ exactly $s$ times, hence 
\begin{align*}
    \int_{\mathbb R^2} \sigma_1(DQ_{s}(\zeta)) \sigma_2(DQ_{s}(\zeta)) = \int_{\mathbb R^2} \sqrt{\det(DQ_{s}(\zeta)^T DQ_{s}(\zeta))} d\zeta = 2 \pi s.
\end{align*}
If $Q_{s}$ were conformal, $\sigma_1(DQ_{s}(\zeta))$ and $\sigma_2(DQ_{s}(\zeta))$ would agree, and the computation of $\int_{\mathbb R^2} \sigma_2(DQ_{s}(\zeta))^2$ would reduce to this beautiful topological argument. This is not quite the case, but $Q_{s}$ can be written as a composition of the conformal branched covering
\begin{align*}
    \zeta \mapsto \zeta^s,
\end{align*}
and the map
\begin{align*}
    (x,y) \mapsto (x, y,0,\ldots,0,1)/\sqrt{1 + x^2 + y^2},
\end{align*}
which is quasi-conformal on compact subsets and independent of $s$. Hence $Q_{s}$ is quasi-conformal on each branch in $|\zeta| \leq 1$, uniformly in $s$, providing a ``soft'' argument that $$\int_{\mathbb R^2} \sigma_2(DQ_{s}(\zeta))^2 d\zeta \gtrsim s.$$

\subsection{Restricting the measure $P$ to the critical set}

To obtain \Cref{thm:main_quadratic} with the sharp weight $\mathcal O(u)^2$, we compute that
\begin{align}
    \label{eq:intro_P_restricted_to_Z}
    P|_{\tilde{\mathcal Z}_s\cap B_1} = (4 \pi \log(2) s^2 - 2 \pi s) d\mathcal H^{n-2}|_{\tilde{\mathcal Z}_s\cap B_1},
\end{align}
where $\tilde{\mathcal Z}_s$ denotes the smooth locus of the $(n-2)$-dimensional component of $\mathcal Z_s$.

This is achieved by comparing the densities of $P|_{\tilde{\mathcal Z}_s\cap B_1}$ and $d\mathcal H^{n-2}|_{\tilde{\mathcal Z}_s\cap B_1}$ near an arbitrary point $p \in \tilde{\mathcal Z}_s\cap B_1$. As before, let $Y \subseteq \mathcal Z_s$ be a small neighborhood of $p$ in $\mathcal Z_s$, and write $\Pi = T_p Y$, interpreted as an affine plane in $\mathbb R^n$. By a blowup argument in a weighted $L^2$-space, we establish that
\begin{align}
    \label{eq:intro_blowup}
    \begin{split}
   \lim_{r\to0}r^{-(n-2)}
   \left\langle\mathcal B(f,f)-\Delta f,\,
      \psi\left(\frac{\cdot-p}{r}\right)\right\rangle
   &=\kappa_s\int_\Pi\psi\,\dd\HH^{n-2} \\ &= \lim_{r\to0}r^{-(n-2)} \kappa_s\int_Y \psi\left(\frac{\cdot - p}{r}\right)\,\dd\HH^{n-2},
   \end{split}
\end{align}
For this argument, we introduce a weight $d\gamma(x) = dx/(1+|x|)^{n+1}$, which on the one hand has finite total mass, but on the other hand has slow enough decay to control the nonlocal operator $(-\Delta)^{\frac12}$ away from the diagonal. It can then be shown that $\mathcal B$ extends to a sesquilinear map from $L^2(\mathbb R^n,\gamma) \times L^2(\mathbb R^n,\gamma)$ to $\mathcal D'(\mathbb R^n)$. Again by the local description of $u$ near $\tilde{\mathcal Z}_s$, there exists $a(p)>0$ such that
\begin{align*}
    f(p + r x) - \left[ s\log\mathrm{dist}(x,\Pi) + s \log r + \log a(p) \right] \to 0
\end{align*}
in $L^2(\mathbb R^n, \gamma)$ as $r \to 0$. Write $L(x) = \log \mathrm{dist}(x,\Pi)$. The computation of the model case $\left\langle \mathcal B(L,L), \psi \right\rangle$ is carried out via the characterization of the half-Laplacian as the normal derivative of the Poisson extension of $L$ to the upper half-space in $\mathbb R^{n+1}$, and yields 
\begin{align*}
 \langle \mathcal{B}(L,L), \psi\rangle = 4\pi\log(2) \int_{\Pi}\psi\dd \mathcal{H}^{n-2}.
\end{align*}
Similarly, $\langle \Delta L, \psi\rangle = 2 \pi \int_{\Pi}\psi\dd \mathcal{H}^{n-2}$. It turns out that the contribution of the normalizing constants $s \log r$ and $\log a(p)$ vanishes in the limit, establishing \eqref{eq:intro_blowup}. Since $p$ was arbitrary, \eqref{eq:intro_P_restricted_to_Z} follows from the Radon--Nikodym theorem applied to $\mathcal H^{n-2}|_{\tilde{\mathcal Z}_s\cap B_1}$.

\Cref{thm:main_quadratic} now follows from the mass bound $P(B_{1}) \leq C_n(1 + \mathcal N)^2$, the fact that $P$ is nonnegative in $B_{\nnradius}$ and the characterization \eqref{eq:intro_P_restricted_to_Z} of $P|_{\tilde{\mathcal Z_s}\cap B_1}$.

\section{Preliminaries}
\label{sec:preliminaries}

\subsection{Remez inequality and log-integrability of the gradient} 
\label{sec:preliminaries_Remez}

Logunov and Malinnikova \cite[Equation (4)]{LogunovMalinnikova2017} established the following inequality for the size of a harmonic function $u$ on measurable subsets $E$ of the unit cube $Q$:
\begin{align}
    \label{eq:Remez_smooth}
    \sup_{Q} |u| \leq C_n \sup_E |u| \left( C_n \frac{|Q|}{|E|} \right)^{K_n N},
\end{align}
where $N = \log \left( \|u\|_{L^\infty(2Q)}/\|u\|_{L^\infty(Q)} \right)$, the doubling index of $u$ on the unit cube. Since the entries of $\nabla u$ are harmonic, the same type of estimate holds for $|\nabla u|$. Moving from the unit cube to a ball strictly contained in $B_2$ is handled by a basic covering argument using quantitative propagation of smallness (see \cite[Equation (2)]{LogunovMalinnikova2017}), and we obtain
\begin{align}
    \label{eq:Remez_gradient}
    \sup_{B_{7/4}} |\nabla u| \leq C_n \sup_E |\nabla u| \left( C_n \frac{|B_{7/4}|}{|E|} \right)^{K_n (1+\mathcal N)},
\end{align}
where \(E\) is any measurable subset of \(B_{7/4}\) with \(|E|>0\). Notably, this inequality remains valid for functions harmonic with respect to a merely $C^\infty$-smooth metric $g$. 
The Remez inequality implies the following estimate for the $L^p$-norms of $\log|\nabla u|$.

\begin{lemma}\label{lem:Remez_Lp}
Let $u$ be a nonconstant harmonic function in $B_2 \subseteq \mathbb R^n$ and assume $\|\nabla u \|_{L^\infty(B_2)} = 1$. Let $\mathcal N$ be the doubling index of the gradient as defined in \eqref{eq:def_doubling}. Then
\begin{align*}
    \| \log |\nabla u| \|_{L^p(B_{7/4})} \leq C_{n,p} \, (1+\mathcal N)
\end{align*}
for every $p \in [1,\infty)$.
\end{lemma}

\begin{proof}
    By assumption, $\sup_{B_{7/4}} |\nabla u| \geq \sup_{B_1} |\nabla u| = e^{-\mathcal N}$. Taking logarithms in inequality \eqref{eq:Remez_gradient} implies that the sublevel set
    \begin{align*}
        E_t = \{x\in B_{7/4}:|\nabla u(x)|\leq e^{-(1+\mathcal N)t} \},
    \end{align*}
    if of nonzero measure, satisfies
    \begin{align*}
        - \mathcal N &\leq \log C_n - (1+\mathcal N)t + K_n\, (1+\mathcal N)\log\frac{C_n|B_{7/4}|}{|E_t|}.
    \end{align*}
    Thus, $|E_t|\leq C_n|B_{7/4}|e^{-t/K_n}$. As a consequence, 
    \begin{align*}
        \int_{B_{7/4}} |\log |\nabla u(x)||^p dx &= p (1+\mathcal N)^p \int_0^\infty t^{p-1} |E_t| dt \\ &\leq C_n \, p (1+\mathcal N)^p \int_0^\infty t^{p-1} e^{-t/K_n} dt < C_{n,p} (1+\mathcal N)^p. \qedhere
    \end{align*}
\end{proof}

\subsection{Holomorphic extension of harmonic functions} Let $w$ be a harmonic function in $B_R\subset\R^n$, where $R>1$. 

\begin{lemma}\label{lem:holext} Fix $\theta\in\BBS^{n-1}$ and consider the function $f(t)=w(t\theta).$ Then there is a holomorphic extension  $\tilde{f}$ of $f$ to the unit disk, such that for any $r\in [0,1)$,
\begin{equation}\label{eq:holext}
\max_{|z|\le r}|\tilde{f}(z)|\le 2\max_{\overline{B_1}}|w|(1-r^2)^{\frac{1-n}{2}}.
\end{equation}
\end{lemma}
\begin{proof}
Using the Poisson kernel in the unit ball, we obtain
\[f(t)=\frac{1}{|\BBS^{n-1}|}\int_{\BBS^{n-1}}\frac{(1-t^2)w(\eta)}{(1-2t\theta\cdot\eta+t^2)^{n/2}}\,d\eta.\]
This function has a holomorphic extension to the unit disk in the complex plane, given by
\[\tilde{f}(z)=\frac{1}{|\BBS^{n-1}|}\int_{\BBS^{n-1}}\frac{(1-z^2)w(\eta)}{(1-2z\theta\cdot\eta+z^2)^{n/2}}\,d\eta=\int_{\BBS^{n-1}}P_{\theta,z}(\eta)w(\eta)\frac{d\eta}{|\BBS^{n-1}|},\]
where $P_{\theta,t}(\eta)=P(t\theta,\eta)$ is the Poisson kernel in the unit ball of $\R^n$ and $P_{\theta,z}(\eta)$ is its holomorphic extension to the unit disk.
We get
\[|\tilde{f}(z)|\le\max_{\BBS^{n-1}}|w|\int_{\BBS^{n-1}}|P_{\theta,z}(\eta)|\frac{d\eta}{|\BBS^{n-1}|}\le \max_{\BBS^{n-1}}|w|\left(\int_{\BBS^{n-1}}|P_{\theta,z}(\eta)|^2\frac{d\eta}{|\BBS^{n-1}|}\right)^{1/2}. \]
To compute the last integral, we note that $\overline{P_{\theta,z}(\eta)}=P_{\theta, \overline{z}}(\eta)$. Moreover, for real $s,t\in (-1, 1)$, the function $x\mapsto P(sx,\theta) $ is harmonic in the unit ball and hence
\begin{align*}\int_{\BBS^{n-1}}P_{\theta, s}(\eta)P_{\theta, t}(\eta)\frac{d\eta}{|\BBS^{n-1}|}&=\int_{\BBS^{n-1}}P(s\eta,\theta)P_{\theta, t}(\eta)\frac{d\eta}{|\BBS^{n-1}|}\\&=P(st\theta,\theta)=\frac{1-s^2t^2}{(1-2st+s^2t^2)^{n/2}}=\frac{1+st}{(1-st)^{n-1}}.\end{align*}
This identity extends to complex values of $s,t\in\D$ and we obtain
\[\int_{\BBS^{n-1}}|P_{\theta,z}(\eta)|^2\frac{d\eta}{|\BBS^{n-1}|}=\int_{\BBS^{n-1}}P_{\theta,z}(\eta)P_{\theta,\overline{z}}(\eta)\frac{d\eta}{|\BBS^{n-1}|}=\frac{1+|z|^2}{(1-|z|^2)^{n-1}}.\]
Thus \eqref{eq:holext} follows.
\end{proof}

\subsection{The leading homogeneous harmonic polynomial and stratification of the critical set}
\label{sec:stratification}

We have the following well known fact on the stratification of the critical set that goes back to the work \cite{CF}; in fact, it follows from the Łojasiewicz structure theorem for analytic varieties. 

\begin{proposition}\label{prop: stratification}
    Let \(n\ge3\), and let \(u\) be a non-constant harmonic function in \(B_1\subset\R^n\).
Let \(s\geq1\) be an integer. Up to a set of \(\HH^{n-2}\)-measure
zero, \(\Z_s\) is covered by countably many real analytic
submanifolds \(Y\subset\Z_s\) of dimension \(n-2\).
\end{proposition}

The following corollary is also well known, though we were unable to find an explicit statement in the literature, so we provide the simple proof below.
\begin{corollary}\label{cor: hhp form}
    Let $u$ and $Y$ be as in Proposition $\ref{prop: stratification}$. For each \(p\in Y\), the leading term in the Taylor expansion of \(u-u(p)\)
at \(p\) depends only on the two coordinates normal to \(Y\) at \(p\).
In suitably chosen orthonormal coordinates \(z_1, \,z_2\) on \((T_pY)^\perp\), it has
the form
\[
   \operatorname{Re}\bigl(c_p(z_1+iz_2)^{s+1}\bigr),
   \qquad c_p\in\mathbb C\setminus\{0\}.
\]
\end{corollary}
\begin{proof}
    Let $s+1$ denote the degree of the first nonzero homogeneous harmonic polynomial in the expansion of $u-u(p)$ about $p$, so that
    \[
    u(p+x)-u(p)=\sum_{d\ge s+1} P_d(x)
    \]
    Write the orthogonal decomposition $x=y+z$ where $y\in T_pY$. 
    
    Since \(Y\subset\Z_s\), the gradient \(\nabla u\) vanishes to order \(s\) at every point of \(Y\). Hence \(D^s u=0\) on \(Y\). It follows that
    \begin{align}
    \label{eq: tangency vanishing}
  D_\tau(D^s u)(p)=0
  \qquad\text{for every }\tau\in T_pY.
  \end{align}
  Thus, we deduce that if $\{v_1,\ldots,v_{n-2}\}$ is an orthonormal basis for $T_pY$ and $\{v_{n-1},v_n\}$ is an orthonormal basis for $(T_pY)^{\perp}$, then 
    \[
    P_{s+1}(x)=P_{s+1}(y+z)=\sum_{|\alpha|=s+1}\frac{1}{\alpha!}\partial_v^{\alpha}u(p)x^\alpha=\hspace{-4mm}\sum_{\substack{|\alpha|=s+1 \\ \alpha_1=\ldots=\alpha_{n-2}=0}} \hspace{-4mm} \frac{1}{\alpha!}\partial_v^{\alpha}u(p)x^\alpha=P_{s+1}(z).
    \]
    We made use of \eqref{eq: tangency vanishing} in deducing that terms with any tangential derivatives vanish. Thus, $P_{s+1}$ only depends on the directions orthogonal to $T_pY$, and by abuse of notation, we will write $P_{s+1}(z_1,z_2)$ in terms of the coordinates it depends on. Since $P_{s+1}$ is harmonic, we immediately deduce by the classification of homogeneous harmonic polynomials in two dimensions that
    \[
    P_{s+1}(z_1,z_2)=c_1\Re((z_1+iz_2)^{s+1})+c_2\Im((z_1+iz_2)^{s+1}).
    \]
    Applying a rotation (if needed) gives the claim.
\end{proof}

\subsection{The half-Laplacian}
\label{sec:half_Laplacian}

For $\phi\in C^\infty_c(\R^n)$, the half-Laplacian of $\phi$ is defined as
\[(-\Delta)^{\frac12}\phi(x)={\mathrm{p.v.}}\, c_n\int_{\R^n}\frac{\phi(x)-\phi(y)}{|x-y|^{n+1}}dy,\]
where $c_n=2|\BBS^n|^{-1}$. On the Fourier side, 
$\mathcal{F}((-\Delta)^{\frac12}\phi)(\xi)=|\xi|\widehat{\phi}(\xi).$

The operator $(-\Delta)^{\frac12}$ naturally extends to the space \[\mathcal{L}_{1/2}(\R^n)=\left\{f\in L^1_{\mathrm{loc}}(\R^n):  \int_{\R^n}\frac{|f(x)|}{1+|x|^{n+1}}dx<+\infty\right\}.\] For $f\in \mathcal{L}_{1/2}$ define its Poisson extension to $\R^{n+1}_+$ by
\[U(x,t)=c_n\int_{\R^n}\frac{tf(y)}{(|x-y|^2+t^2)^{(n+1)/2}}dy.\]
Then $(-\Delta)^{\frac12}f(x)=-\partial_t U(x,0)$ in the sense of distributions.

We observe that
\[
(-\Delta)^{\frac12}\phi(x) = {\mathrm{p.v.}}\, c_n\int_{\R^n}\frac{\phi(x)-\phi(y+x)}{|y|^{n+1}}dy= \frac{c_n}2\int_{\mathbb{S}^{n-1}} {\mathrm{p.v.}} \int_{\R}\frac{\phi(x)-\phi(x+t\theta)}{|t|^2}dtd\theta.
\]
Recall the quantity \(d_n\) that first appeared in \eqref{eq:intro_def_m},
\begin{align*}
    d_n = \int_{\mathbb S^{n-1}} |\theta_1| \, d\theta.
\end{align*}
Denoting $\phi_{x,\theta}(t)=\phi(x+t\theta)$, one can compute that
\begin{equation}
\label{eq:half_Laplacian_spherical_average}
(-\Delta)^{\frac12}\phi(x)= \frac{1}{d_n} \int_{\BBS^{n-1}}(-\Delta)^{\frac12}_{\R}\phi_{x,\theta}(0)d\theta.
\end{equation}
Here, \((-\Delta)_{\mathbb R}^{\frac12}\) denotes the one-dimensional
half-Laplacian acting on the function
\(\phi_{x,\theta}\) of one variable. The identity \eqref{eq:half_Laplacian_spherical_average} extends to $f\in \mathcal{L}_{1/2}(\R^n)$ in the sense of distributions.

The inverse half-Laplacian has a similar description as a spherical average: for $\phi \in C^\infty_c(\mathbb R^n)$,
\begin{align}
    \label{eq:inverse_half_Laplacian}
    \begin{split}
    (-\Delta)^{-\frac12} \phi(x) &= \frac{2}{\pi (n-1)  d_n} \int_{\R^n} \frac{1}{|x-y|^{n-1}} \phi(y) dy \\
    &= \frac{1}{\pi (n-1) d_n} \int_{\mathbb S^{n-1}} \int_{\R} \phi(x + t\theta) dt d\theta.
    \end{split}
\end{align}
\begin{lemma}\label{lem:fourier_bilinear}
There is a constant \(C_n\) such that, for all \(f, g \in {C}^{\infty}_c(\R^n)\) and $\varphi \in C^\infty_c(\mathbb R^n)$,
\begin{equation}\label{eq:fourier}
  \left|\int_{\R^n}
    \left( (-\Delta)^{\frac12}\bar f\, (-\Delta)^{\frac12} g
          - \nabla \bar f \cdot \nabla g  \right) \varphi \, \dd x\right|
  \leq C_n \|\mathcal F(\Delta\varphi)\|_{L^1(\R^n)} \norm{f}_{L^2(\R^n)} \norm{g}_{L^2(\R^n)}. 
\end{equation}
Moreover, the map $f \mapsto |(-\Delta)^{\frac12} f|^2 -|\nabla f(x)|^2$, initially defined for $f \in C^\infty_c(\mathbb R^n)$, extends to a continuous map from $L^2(\mathbb R^n)$ to $\mathcal D'(\mathbb R^n)$.
\end{lemma}

\begin{proof}
Since
\[
  \mathcal F( (-\Delta)^{\frac12}f )(\xi)=|\xi|\widehat f(\xi),
  \qquad
  \mathcal F( \partial_j f )(\xi)=i\xi_j\widehat f(\xi),
\]
using Fourier inversion we have
\begin{align*}
  &\int_{\R^n} \left( (-\Delta)^{\frac12}\bar f(x) \, (-\Delta)^{\frac12} g(x)
          - \nabla \bar f(x) \cdot \nabla g(x)  \right) \varphi(x) \dd x\\
  &\qquad=\frac{1}{(2\pi)^{2n}}
    \int_{\R^n}\int_{\R^n}
    \widehat\varphi(\xi-\xi')
    \bigl(|\xi||\xi'|-\xi\cdot\xi'\bigr)
    \overline{\widehat f(\xi)}\,\widehat g(\xi')
    \,\dd\xi\,\dd\xi'.
\end{align*}
The difference \(|\xi||\xi'|-\xi\cdot\xi'\) vanishes when \(\xi=\xi'\). More precisely,
\[
  0\leq |\xi||\xi'|-\xi\cdot\xi'
  =\frac12\left(|\xi-\xi'|^2-(|\xi|-|\xi'|)^2\right)
  \leq \frac12|\xi-\xi'|^2.
\]
Setting \(\xi''=\xi-\xi'\), we obtain
\begin{align*}
  &\left|\int_{\R^n} \left( (-\Delta)^{\frac12}\bar f(x) \, (-\Delta)^{\frac12} g(x)
          - \nabla \bar f(x) \cdot \nabla g(x)  \right) \varphi(x) \dd x\right|\\
  &\qquad\leq\frac{1}{2(2\pi)^{2n}}
    \int_{\R^n}|\xi''|^2|\widehat\varphi(\xi'')|
    \left(\int_{\R^n}
      |\widehat f(\xi'+\xi'')|\,|\widehat g(\xi')|
      \,\dd\xi'\right)\dd\xi''.
\end{align*}
By the Cauchy--Schwarz inequality and Plancherel's identity,
\[
\begin{aligned}
  \int_{\R^n}|\widehat f(\xi'+\xi'')|\,|\widehat g(\xi')|\,\dd\xi'
  \leq \norm{\widehat f}_{L^2(\R^n)} \norm{\widehat g}_{L^2(\R^n)} = (2\pi)^n \norm{f}_{L^2(\R^n)} \norm{g}_{L^2(\R^n)},
\end{aligned}
\]
uniformly in \(\xi''\). This yields the first claim, with $C_n = \frac{1}{2(2\pi)^n}$.

Fix an arbitrary compact set $K \subseteq \mathbb R^n$. For every $\varphi \in C^\infty_c(\mathbb R^n)$ with $\supp(\varphi) \subseteq K$, we then have $\| \mathcal F(\Delta \varphi) \|_{L^1(\mathbb R^n)} \leq C_K \| \varphi \|_{C^{n+3}(\mathbb R^n)}$. Hence, the map $(f , g) \mapsto (-\Delta)^{\frac12} \bar f \, (-\Delta)^{\frac12} g  - \nabla \bar f \cdot \nabla g$ extends to a continuous sesquilinear map from $L^2(\mathbb R^n) \times L^2(\mathbb R^n)$ to $\mathcal D'(\mathbb R^n)$, implying the second claim.
\end{proof}
As a result of this lemma, we may define the sesquilinear form $\mathcal{B}:L^2(\R^n)\times L^2(\R^n)\rightarrow \mathcal{D}'(\R^n)$ via the formula
\begin{equation}\label{eq: bilin form def}
    \langle \mathcal{B}(f,g),\varphi\rangle =\int_{\R^n}
    \left( (-\Delta)^{\frac12}\bar f\, (-\Delta)^{\frac12} g
          - \nabla \bar f \cdot \nabla g  \right) \varphi\dd x.
\end{equation}

\section{Nonnegativity of the measure \texorpdfstring{$P$}{P}}
\label{sec:nonnegativity}

In this section, we prove \Cref{thm:main_Radon_measure}. Let $\chi \in C^\infty_c(\mathbb R^n)$ with $\supp \chi \subseteq B_{7/4}$, \(0\le\chi\le 1\) and $\chi \equiv 1$ on $B_{3/2}$. We first regularize $f = \chi \log|\nabla u|$ by ``pushing off'' the gradient in an $(n+1)\text{st}$ direction:
\begin{align}
    \label{eq:nonnegativity_regularizations_definitions}
    W_\varepsilon &= (\nabla u, \varepsilon), & S_\varepsilon &= W_\varepsilon/|W_\varepsilon|, & w_\varepsilon &= \log|W_\varepsilon|, &f_\varepsilon &= \chi \log|W_\varepsilon|,
\end{align}
where \(0<\varepsilon\leq 1\). This regularization has the advantage that $W_\varepsilon$ is still a vector field with harmonic components, although now valued in $\mathbb R^{n+1}$. Note that $f_\varepsilon(x) \to f(x)$ from above as \(\varepsilon\to0\) wherever $|\nabla u(x)| \neq 0$.

In analogy with the expression $P$ from \Cref{thm:main_Radon_measure}, define
\begin{align}
    \label{eq:nonnegativity_P_epsilon_definition}
    P_\varepsilon = \left(\mathcal A - (-\Delta)^{\frac12}f_\varepsilon\right)^2 - |\nabla f_\varepsilon|^2 - \Delta f_\varepsilon,
\end{align}
where $\mathcal A \geq C(1+\mathcal N)$ is a large constant, with $C = C_n$ to be chosen later. Of course, $P_\varepsilon$ is a smooth function. Most of this section is concerned with establishing that $P_\varepsilon > 0$ on \(B_{\nnradius}\) if $\mathcal A$ is chosen sufficiently large.

\begin{proposition}
    \label{prop:nonnegativity_P_varepsilon}
    There exists a dimensional constant $C_n$ such that for any $\mathcal A \geq C_n (1+\mathcal N)$, $P_\varepsilon$ as defined in \eqref{eq:nonnegativity_P_epsilon_definition} is positive on \(B_{5/4}\) for any $\varepsilon \in (0,1]$.
\end{proposition}

With \Cref{prop:nonnegativity_P_varepsilon} in hand, \Cref{thm:main_Radon_measure} will follow quickly. The proof of \Cref{prop:nonnegativity_P_varepsilon} needs three preparatory lemmas.

\subsection{Estimate by the half-Laplacian}
\label{sec:half_Laplacian_estimate}
We fix $\varepsilon\in (0, 1]$ and write $W=W_\varepsilon$, $S=S_\varepsilon$ and $f=f_\varepsilon$ for the remainder of this subsection. For $x\in B_{\nnradius}$ and $\theta\in\BBS^{n-1}$, we define $f_{x,\theta}(t)=f(x+t\theta)$ for $t\in\R$, viewing \(f_\varepsilon\) as the extension by zero of \(\chi\log|W_\varepsilon|\) outside of $B_2$. 
Recall that $\chi \equiv 1$ on $B_{3/2}$, so $f_\varepsilon$ agrees with $\log|W_\varepsilon|$ on a strictly bigger ball than $B_{5/4}$.
\begin{lemma}
\label{l:HL1}
     There exists an absolute constant $a>0$  such that
     \begin{align}
        \label{eq:half_laplacian_line_estimate}
         -(-\Delta)^{\frac12}_\R f_{x,\theta}(0)\ge |DS(x)\theta| - a\left(\int_\R |f_{x,\theta}(t)| dt + n\right),
     \end{align}
     for all $x \in B_{5/4}$ and \(\theta\in\BBS^{n-1}\).
\end{lemma}
\begin{proof} 
Let $U(\zeta)$ be the Poisson extension of the function $f_{x,\theta}(t)=f(x+t\theta)$ to the upper half-plane $\mathbb{C}^+=\{\zeta:\Im\zeta >0\}$. 
By one of the many equivalent characterizations of the half-Laplacian, $-(-\Delta_\R)^{\frac12} f_{x,\theta}(0) = \partial_y U(0)$. Our aim is thus to estimate $\partial_y U(0)$. In order to obtain this estimate, we construct two auxiliary  functions $L$ and $H$ in a complex half disc $\D^+_r=\{\zeta: |\zeta|<r, \Im\zeta>0\}$, such that $H$ is harmonic and $L$ is subharmonic in $\D_r^+$. These functions  also satisfy  $H(\zeta)\ge L(\zeta)$ on $\partial \D^+_r$ and  $H(0)=L(0)$. The Hopf lemma then implies that $\partial_y H(0)\ge \partial_y L(0)$. To conclude, we bound the difference $\partial_y(H-U)(0)$ from above. 

By the definition of $S(x)$ we have $S(x)\cdot DS(x)(\theta)=0$. We define $T(x)=|DS(x)(\theta)|^{-1}DS(x)(\theta)$ when $DS(x)(\theta)\neq 0$ and we choose any unit vector $T(x)\in\BBS^{n}$ such that $S(x)\cdot T(x)=0$ otherwise. Both cases give
\begin{equation}\label{eq:T}
   DS(x)(\theta)\cdot T=|DS(x)(\theta)|. 
\end{equation}

    We consider the function $h(t)=W(x+t\theta)\cdot(S(x)-iT(x))$. Since the components of $W$ are harmonic in $B_{2}$ and $x\in B_{5/4}$, by \Cref{lem:holext} the function $h(t)$  has a holomorphic extension to the complex disk $\D_{1/4}$. Moreover $|h(\zeta)|\le K^n$ for some absolute constant $K > 1$. For \(t\in[-\frac14,\frac14]\), the components of $W(x+t\theta)$ are real and, 
    \begin{align*}
        |h(t)|^2&=|W(x+t\theta)\cdot S(x)|^2+|W(x+t\theta)\cdot T(x)|^2\le |W(x+t\theta)|^2,\\ h(0)&=W(x)\cdot(S(x)-iT(x))=|W(x)|S(x)\cdot(S(x)-iT(x))=|W(x)|.
         \end{align*}
We define $L(\zeta)=\log|h(\zeta)|$ for $\zeta\in\D_{1/4}$. This is a subharmonic function which satisfies
\begin{equation}
    L(0)=\log|W(x)|,\quad L(t)\le \log|W(x+t\theta)|,\ -{\frac14}\le t\le {\frac14},\quad L(\zeta)\le n\alpha,
\end{equation}
where $\alpha=\log K > 0.$ We compute the normal derivative $\partial_y L(0)$ using the fact that $L(\zeta)=\Re \log h(\zeta)$, where $\log h(\zeta)$ is holomorphic near zero,
\[\partial_y L(0)=\Re i\partial_\zeta \log h(0)=\Re i\frac{h'(0)}{h(0)}=\frac{\partial_\theta W(x)\cdot T}{|W(x)|}.\]
On the other hand,  differentiating the identity $W(x+t\theta)=S(x+t\theta)|W(x+t\theta)|$ and taking into account that $T\cdot S(x)=0$ and \eqref{eq:T}, we get
\[\partial_\theta W(x)\cdot T=DS(x)\theta\cdot T|W(x)|=|DS(x)\theta||W(x)|.\]
Therefore $\partial_y L(0)=|DS(x)\theta|$.

 We omit the subscripts and write $f(t)$ for $f_{x,\theta}(t)$ till the end of the proof. Let $H$ be the unique bounded harmonic function in $\D^+_{1/4}$ such that $H=f$ on $(-\frac14,\frac14)$ and $H=n\alpha$ on $\partial\D^+_{1/4}\setminus(-\frac14,\frac14)$. Then $H\ge L$ on $\partial \D^+_{1/4}$ and $H(0)=L(0)$. By the Hopf lemma,
\begin{equation}\label{eq:Hopf}
\partial_y H(0)\ge \partial_y L(0)=|DS(x)(\theta)|.
\end{equation}
It remains to compare $\partial_y U(0)$ and $\partial_y H(0).$

Let $V(\zeta)$ be the Poisson extension to the upper half plane of the function $(f-{n\alpha})\chi_{[-\frac14,\frac14]}$. Then 
\[H(\zeta)=n\alpha+V(\zeta)-V(({\frac14})^2\overline{\zeta}^{-1}).\]
We see that $H$ is harmonic in $\D^+_{1/4}$, $H(t)=n\alpha+V(t)-V({(\frac14)}^2t^{-1})=f(t)$ for {$0<|t|<\frac14$}, {\(H(0)=f(0)\) by continuity} and, for $|\zeta|=\frac14$ {with \(\mathrm{Im}\,\zeta\ge0\)}, $H(\zeta)=n\alpha.$
Hence, for small enough $y>0$,
\[H(iy)=n\alpha+\frac{y}{\pi}\int_{-r}^r \frac{f(t)-n\alpha}{t^2+y^2}dt-\frac{r^2}{\pi y}\int_{-r}^r\frac{f(t)-n\alpha}{t^2+r^4y^{-2}}\,dt,\]
where we write \(r=\frac14\).
Collecting the terms with $\alpha$, we get
\[H(iy)=\frac{2n\alpha}{\pi}\Im\log\frac{r+iy}{r-iy}
+\frac{y}{\pi}\int_{-r}^r
\left(\frac{1}{t^2+y^2}
-\frac{r^2}{r^4+t^2y^2}\right)f(t)\,dt.
\]
We also have
\[U(iy)=\frac{y}{\pi}\int_\R \frac{f(t)}{t^2+y^2}dt.\]
Then
\[H(iy)-U(iy)=\frac{2n\alpha}{\pi}\Im\log\frac{r+iy}{r-iy}
-\frac{y}{\pi}\int_{-r}^r\frac{r^2}{r^4+t^2y^2}f(t)\,dt-\frac{y}{\pi}\int_{|t|>r}\frac{f(t)}{t^2+y^2}\,dt.\]
Finally, we compute the difference of the derivatives
\[\partial_yH(0)-\partial_yU(0)=\frac{4n\alpha}{\pi r}-\frac{1}{\pi r^2}\int_{-r}^r f(t)\,dt-\frac{1}{\pi}\int_{|t|>r}\frac{f(t)}{t^2}\,dt.\]
This implies $\partial_y U(0)\ge |DS(x)(\theta)|-a\|f_{x,\theta}\|_{L^1(\R)}-nb$,
where $a={\pi^{-1}}r^{-2}$ and $b=4\alpha\pi^{-1}r^{-1}.$
\end{proof}

Next, we average this estimate over the directions emanating from $x$. Recall the matrix norm
\begin{align*}
    \mathfrak m(H) = \frac{1}{d_n} \int_{\mathbb S^{n-1}} |H\theta| d\theta
\end{align*}
introduced in \eqref{eq:intro_def_m}.

\begin{corollary}
\label{cor:half_Laplacian_estimate}
Let $f$, $S$ and $a$ be as in \Cref{l:HL1}. There exists a dimensional constant \(C_n\) such that for any $x\in B_{5/4}$,
    \begin{align*}
        C_n - a \pi (n-1) \, (-\Delta)^{-\frac12} f(x) -(-\Delta)^{\frac{1}{2}}f(x)\ge \m(DS(x)).
    \end{align*}
\end{corollary}

\begin{proof}
    Fix $x \in B_{5/4}$. By the formulas \eqref{eq:half_Laplacian_spherical_average} and \eqref{eq:inverse_half_Laplacian} for the half-Laplacian and its inverse:
    \begin{align*}
        (-\Delta)^{\frac12}f(x) &= \frac{1}{d_n} \int_{\BBS^{n-1}}(-\Delta)^{\frac12}_{\R}f_{x,\theta}(0)d\theta \\
        (-\Delta)^{-\frac12} f(x) &= \frac{1}{\pi (n-1) d_n} \int_{\mathbb S^{n-1}} \int_{\R} f(x + t\theta) dt d\theta
    \end{align*}
    Thus, integrating the inequality \eqref{eq:half_laplacian_line_estimate} over $\theta \in \mathbb S^{n-1}$ and dividing by $d_n$ yields
    \begin{align}\label{eq:cor43}
        - (-\Delta)^{\frac12} f(x) &\geq \mathfrak m(DS) - a \pi (n-1) (-\Delta)^{-\frac12}|f| - a n \frac{|\BBS^{n-1}|}{d_n}.
    \end{align}
Since \(f\leq\varepsilon\chi\), we can estimate $|f|$ from above by $2\varepsilon \chi - f$. Since the kernel of \((-\Delta)^{-\frac12}\) is positive, and $(-\Delta)^{-\frac 12}\chi \lesssim_n 1$, we may absorb $|\BBS^{n-1}|/d_n$ and $\varepsilon(-\Delta)^{-\frac 12}\chi$ into $C_n$.
\end{proof}

\subsection{Hilbert-Schmidt norm identity}
\begin{lemma}\label{lem: HS id}
    \(
    \norm{DS_{\varepsilon}}_{\HS}^2 = \Delta w_{\varepsilon}+|\nabla w_{\varepsilon}|^2.
    \)
\end{lemma}
\begin{proof}
    Since $S_{\varepsilon}$ has constant length, applying the Laplacian gives the useful identity
    \[
    0=\sum_{j=1}^n\partial_j^2(|S_{\eps}|^2)=2S_{\eps}\cdot\Delta S_{\eps}+2 \trace((DS_{\eps})^T(DS_{\eps}))
    \]
    from which it follows that 
    \begin{equation}
        \norm{DS_{\eps}}_{\HS}^2 = -S_{\eps}\cdot \Delta S_{\eps}.
    \end{equation}
    On the other hand, since $W_{\eps}=e^{w_{\eps}}S_{\eps}$ has harmonic components,
    \[
    0=\Delta (e^{w_{\eps}}S_{\eps})=e^{w_{\eps}}(\Delta w_{\eps}S_{\eps}+|\nabla w_{\eps}|^2S_{\eps} + 2 (DS_{\eps})\nabla w_{\eps}+\Delta S_{\eps})
    \]
    Taking the inner product with $S_{\eps}$ and rearranging, the third term vanishes since $S_{\eps}^T DS_{\eps} = 0$, and we deduce
    \[
    \norm{DS_{\varepsilon}}_{\HS}^2 = \Delta w_{\varepsilon}+|\nabla w_{\varepsilon}|^2. \qedhere
    \]
\end{proof}

\subsection{Linear algebra lemma}
\begin{lemma}\label{lem: lin alg}
    There is an absolute constant $k>0$ such that for any real matrix $H$ with $n$ columns and $m\ge n$ rows, we have the estimate
\begin{equation}\label{eq:gap}
  \m(H)^2-\norm{H}_{\HS}^2
  \geq k\sum_{j=2}^n\sigma_j(H)^2.
\end{equation}
\end{lemma}
\begin{proof}
    We may rescale so that $\norm{H}_{\HS}^2=1$. By applying a singular value decomposition to $H$ and using the fact that orthogonal matrices preserve lengths, we may further assume that $H$ (which may be non-square) is diagonal with its nonzero entries being its singular values $\sigma_1\ge \sigma_2\ge\ldots\ge \sigma_n$. We also denote $\lambda_j=\sigma_j^2$, so that our normalization implies $\sum_j\lambda_j=1$. Now that we have diagonalized, we have that
    \[
    \m(H)=\frac{1}{d_n} \int_{\BBS^{n-1}} \left(\sum_{j=1}^n \lambda_j\theta_j^2\right)^{1/2}\,d\theta.
    \]
    Using the normalization $\sum_j\lambda_j=1$, we write
    \[\sum_{j=1}^n\lambda_j\theta_j^2=\sum_{i,j}\lambda_i\lambda_{j}\frac{\theta_i^2+\theta_j^2}{2}.\]
    Then by the Minkowski inequality,
    \[\m(H)\ge \frac{1}{d_n}\left(\sum_{i,j}\lambda_i\lambda_j\left(\int_{\BBS^{n-1}}\sqrt{\frac{\theta_i^2+\theta_j^2}{2}}d\theta\right)^2\right)^{1/2}.\]
    Hence
    \[\m(H)^2\ge \sum_{i,j}\lambda_i\lambda_j\left(\frac{1}{d_n}\int_{\BBS^{n-1}}\sqrt{\frac{\theta_i^2+\theta_j^2}{2}}d\theta\right)^2=\sum_i\lambda^2_i+\sum_{i\neq j} \frac{c^2}{2}\lambda_i\lambda_j,\]
    where $c=d_n^{-1}\int_{\BBS^{n-1}}\sqrt{\theta_1^2+\theta_2^2}d\theta=\pi/2.$
    Therefore
    \[\m(H)^2\ge\left(\sum_i\lambda_i\right)^2+\left(\frac{\pi^2}{8}-1\right)\sum_{i\neq j}\lambda_i\lambda_j.\]
    We obtain
    \[\m(H)^2-\|H\|_{HS}^2\ge k\frac{\sum_{i\neq j}\sigma^2_i\sigma^2_j}{\sum_j\sigma_j^2}\ge k\sum_{j=2}^n\sigma_j^2,\]
    with $k=\frac{\pi^2}{8}-1$.
\end{proof}

\subsection{Bounds for the measure \texorpdfstring{$P$}{P}}

We are now equipped to establish positivity of $P_\varepsilon$.

\begin{proof}[Proof of \Cref{prop:nonnegativity_P_varepsilon}]
    We combine the results of \Cref{cor:half_Laplacian_estimate}, \Cref{lem: HS id} and \Cref{lem: lin alg}:
    \begin{align*}
        \left({C_n -  a\pi(n-1)} (-\Delta)^{-\frac12} f_\varepsilon(x) -(-\Delta)^{\frac{1}{2}}f_\varepsilon(x)\right)^2 &\ge \m(DS_\varepsilon(x))^2 \\\
        &\ge \|DS_\varepsilon(x)\|_{HS}^2 = \Delta f_\varepsilon(x) + |\nabla f_\varepsilon(x)|^2,
    \end{align*}
    for all $x \in B_{5/4}$. A pointwise estimate for $(-\Delta)^{-\frac12} f_\varepsilon(x)$ is easy to obtain. {By \eqref{eq:inverse_half_Laplacian},} $\supp f_\varepsilon \subseteq {B_{7/4}}$ and since we also have {$1/|y|^{n-1}\in L^{\frac{n+1}{n}}(B_{7/2})$}, we deduce
    \begin{align*}
       \left| (-\Delta)^{-\frac12} f_\varepsilon(x)\right| &= {\frac{2}{\pi (n-1) d_n} }\left|\int_{\R^n} \frac{1}{|x-y|^{n-1}} f_\varepsilon(y) dy \right|\\
        &\leq {\frac{2}{\pi (n-1)  d_n} }\left\| 1/|\cdot|^{n-1} \right\|_{L^{\frac{n+1}{n}}({B_{7/2}})} \| f_\varepsilon \|_{L^{n+1}(\R^n)} \\
        &\leq C_n \| f_\varepsilon \|_{L^{n+1}(\mathbb R^n)}.
    \end{align*}
    Finally, by \Cref{lem:Remez_Lp}, $\| f_\varepsilon \|_{L^{n+1}(\mathbb R^n)} \leq C_n(1+\mathcal N)$. After possibly increasing \(C_n\), it follows that for $\mathcal A \geq C_n(1+\mathcal N)$, 
    \begin{align*}
        (\mathcal A - (-\Delta)^{\frac{1}{2}}f_\varepsilon(x))^2 &>   \Delta f_\varepsilon(x) + |\nabla f_\varepsilon(x)|^2
    \end{align*}
    for all $x \in B_{5/4}$ as claimed.
\end{proof}

Consequently, estimates on the integral of $P_\varepsilon$ are easy to establish.

\begin{proposition}
    \label{prop:bounds_on_P_epsilon}
    Let $\varphi\in {C}^{\infty}_c(B_{3/2})$. Then we have
    \[
    |\langle P_{\eps},\varphi\rangle |\le C_{\varphi}(\mathcal{A}+\norm{f_{\eps}}_{L^2(\mathbb R^n)})^2
    \]
    for all $\varepsilon \in (0,1]$. 
\end{proposition}

Since $\varphi$ is later chosen to be a fixed bump function, quantities involving norms of $\varphi$ will only contribute dimensional constants to \Cref{thm:main_Radon_measure}.

\begin{proof}
    Several terms are easy to estimate:
    \[
    \left|\int_{B_{3/2}}\varphi(x) \mathcal A^2\dd x\right|\le C_{\varphi}\mathcal{A}^2.
    \]
    By Green's identity,
    \[
   \left| \int_{B_{3/2}} \varphi(x)\Delta f_{\eps}(x)\dd x\right|=\left|\int_{B_{3/2}}f_{\eps}(x)\Delta \varphi(x)\dd x\right|\le C_{\varphi}\norm{f_{\eps}}_{L^2(\mathbb R^n)}.
    \]
    The cross term can be dealt with similarly
    \[
    \left|\int_{B_{3/2}} -\varphi(x)(-\Delta)^{\frac12} f_{\eps}(x)\dd x\right|=\left|\int_{\R^n}-f_{\eps}(x)(-\Delta)^{\frac12}\varphi(x)\dd x\right|\le C_{\varphi} \norm{f_{\eps}}_{L^2(\mathbb R^n)}.
    \]
    Finally, the two remaining terms can be grouped and estimated via Lemma \ref{lem:fourier_bilinear}:
    \[
    \left|\int_{B_{3/2}} \varphi(x)\left(|(-\Delta)^{\frac12} f_{\eps}(x)|^2-|\nabla f_{\eps}(x)|^2 \right)\dd x\right|\le C_{\varphi} \norm{f_{\eps}}_{L^2(\mathbb R^n)}^2. \qedhere
    \]
\end{proof}

Taking the limit as $\varepsilon \to 0$ yields our first main theorem.

\begin{proof}[Proof of \Cref{thm:main_Radon_measure}]
    Let $P_\varepsilon$ and $P$ be as defined in \eqref{eq:nonnegativity_P_epsilon_definition} and \eqref{eq:intro_definition_P_rigorous}, respectively. Taking \(\A=C(1+\N)\), we obtain
    \begin{align*}
        P_\varepsilon = C^2(1+\mathcal N)^2 - 2 C(1+\mathcal N) (-\Delta)^{\frac12} f_\varepsilon + \mathcal B(f_\varepsilon,f_\varepsilon) - \Delta f_\varepsilon.
    \end{align*}
    As $\varepsilon \to 0$, $f_\varepsilon(x)$ converges from above to $f(x)$ wherever $f(x) > -\infty$, hence almost everywhere on $\mathbb R^n$. Since $f \in L^2(\mathbb R^n)$, it follows that $f_\varepsilon \to f$ in $L^2(\mathbb R^n)$. By continuity, $(-\Delta)^{\frac12} f_\varepsilon \to (-\Delta)^{\frac12} f$ and $\Delta f_\varepsilon \to \Delta f$ in $\mathcal D'(\mathbb R^n)$. Finally, $\mathcal B(f_\varepsilon,f_\varepsilon) \to \mathcal B(f,f)$ in $\mathcal D'(\mathbb R^n)$ by \Cref{lem:fourier_bilinear}. Thus, $P_\varepsilon \to P$ in the sense of distributions.

    For every nonnegative test function $\varphi \in C^\infty_c(B_{5/4})$, we have $\left\langle P_\varepsilon, \varphi \right\rangle \geq 0$, since $P_\varepsilon(x) > 0$ on $B_{5/4}$ by \Cref{prop:nonnegativity_P_varepsilon}. Taking limits shows $\left\langle P, \varphi \right\rangle \geq 0$. Since $\varphi$ is arbitrary, $P$ is represented by a nonnegative Radon measure on $B_{5/4}$.

    The final claim of \Cref{thm:main_Radon_measure} follows from \Cref{prop:bounds_on_P_epsilon}, after fixing a nonnegative bump function $\eta \in C^\infty_c(B_{5/4})$ with $\eta \equiv 1$ on $B_{1}$ and $0\le \eta\le 1$:
    \begin{align*}
        P(B_{1}) &\leq \left\langle P, \eta \right\rangle = \lim_{\varepsilon \to 0} \left\langle P_\varepsilon, \eta \right\rangle \leq \lim_{\varepsilon \to 0} C_\eta \left(C_n (1+\mathcal N) + \|f_\varepsilon\|_{L^2(\R^n)}\right)^2 \\ &= C_\eta \left(C_n (1+\mathcal N) + \|f\|_{L^2(\R^n)}\right)^2 \leq C_{n,\eta} (1+\mathcal N)^2
    \end{align*}
    For the first inequality, nonnegativity of $P$ on $B_{5/4}$ was crucial. In the last inequality, \Cref{lem:Remez_Lp} was used to estimate $\|f\|_{L^2(\R^n)} \leq C_n (1+\mathcal N)$. 
\end{proof}

\section{A shortcut to estimates for the critical set}
\label{sec:shortcut}

In this section, we prove \Cref{thm:P_restricted_to_C_lower_bound}. First, we consider the model case.

\begin{lemma}
    \label{lem:model_calculation_singular_values}
    Fix $s \in \mathbb N$, $s \geq 1$. Let $Q_s: \mathbb C \to \R^{n+1}$, 
    \begin{align*}
        Q_s(\zeta) = (1+|\zeta|^{2s})^{-1/2} \left(\Re(\zeta^s),\Im(\zeta^s),0,\ldots,0,1\right)
    \end{align*}
    Then
    \begin{align}
        \int_{\mathbb R^2} \sigma_2(DQ_s(\zeta))^2 \dd\zeta = s \pi 
    \end{align}
\end{lemma}

\begin{proof}
    We write $Q_s(\zeta)$ as a composition of two maps, 
    \begin{align*}
        Q_s(\zeta) &= R \circ T_s(\zeta), &R(z) &= \left(\Re(z),\Im(z),0,\ldots,0,1\right)/\sqrt{1+|z|^2}, &T_s(\zeta) &= \zeta^s
    \end{align*}
    In polar coordinates, the derivative matrix $DR$ has orthogonal columns, and so its singular values are easily computed to be $\sigma_1(DR(z)) = 1/\sqrt{1+|z|^2}$ and $\sigma_2(DR(z)) = 1/(1+|z|^2)$, respectively. Since $DT_s(\zeta)$ 
    acts by complex multiplication with \(s\zeta^{s-1}\), $\sigma_1(DT_s(\zeta)) = \sigma_2(DT_s(\zeta)) = s|\zeta|^{s-1}$, and it follows that
    \begin{align*}
        \sigma_1(DQ_s(\zeta)) &= \frac{s |\zeta|^{s-1}}{\sqrt{1+|\zeta|^{2s}}}, &
        \sigma_2(DQ_s(\zeta)) &= \frac{s |\zeta|^{s-1}}{1+|\zeta|^{2s}}.
    \end{align*}
    The integral of $\sigma_2(DQ_s(\zeta))^2$ can be computed exactly:
    \begin{align*}
        \int_{\mathbb C} \sigma_2(DQ_s(\zeta))^2 d\zeta &= \int_{\mathbb C} \frac{s^2 |\zeta|^{2s-2}}{(1+|\zeta|^{2s})^2} d\zeta \\ &= \pi s \int_{0}^\infty \frac{2s r^{2s-1} dr}{(1+r^{2s})^2}  = \pi s \int_{0}^\infty \frac{dt}{(1+t)^2} = \pi s. \qedhere
    \end{align*}
\end{proof}

With this computation in hand, we can establish \Cref{thm:P_restricted_to_C_lower_bound}.

\begin{proof}[Proof of \Cref{thm:P_restricted_to_C_lower_bound}]
    By the stratification of $\mathcal Z_s$ (\Cref{prop: stratification}), the set $\mathcal Z_s$ is covered, up to a set of $\mathcal H^{n-2}$-measure zero, by countably many real-analytic submanifolds of codimension $2$. It suffices to check this statement near an arbitrary smooth point $p\in B_1$ in one of these submanifolds.

    Let $Y \subseteq \mathcal Z_s$ be a sufficiently small 
    neighborhood of $p$ in this submanifold, parametrized by $\phi: U \to \R^n (\supseteq Y)$, on which there exists a smooth choice of an orthonormal basis $\nu_1, \nu_2$ of the normal bundle $(T Y)^\bot$. The tubular neighborhood theorem states that, for small enough radii $\rho > 0$,
\begin{align*}
    \Phi: U \times \mathbb D_{\rho} &\to \mathbb R^n, \\
    (y,z) &\mapsto \phi(y) + \Re(z) \nu_1(y) + \Im(z) \nu_2(y)
\end{align*}
is a diffeomorphism onto its image, which we denote by $T_\rho$. We write $\Phi_y$ for the map $z \mapsto \Phi(y,z)$. By construction, $\Phi_y$ is an isometry onto its image for each $y$. Furthermore, $\mathrm{Ran}(D_z \Phi(y,0))$ is perpendicular to $\mathrm{Ran}(D_y \Phi(y,0)) = T_{\phi(y)} Y$, and so, $|\det D\Phi(y,0)| = \sqrt{\det(D\phi(y)^T D\phi(y))}$. In fact, $\lim_{z \to 0} J_{\Phi}(y,z) = \sqrt{\det (D\phi(y)^T D\phi(y))}$ uniformly in $y$.

We will show that for all \(y\in U\) and any $\rho(\varepsilon)$ with $\lim_{\varepsilon \to 0} \rho(\varepsilon) = 0$ and $\lim_{\varepsilon \to 0} \rho(\varepsilon)/\varepsilon^{\frac1s} = \infty$, 
\begin{align}
    \label{eq:intro_disk_lower_bound}
    \liminf_{\varepsilon \to 0} \int_{\mathbb D_{\rho(\varepsilon)}} \sigma_2(DS_\varepsilon \circ \Phi_y)^2 dz \geq \pi s.
\end{align}
Once this is established, the lower bound \eqref{eq:intro_liminf_linear} follows:
\begin{align*}
    \liminf_{\varepsilon \to 0} \int_{T_{\rho(\varepsilon)}} \sigma_2(DS_\varepsilon)^2 &= 
    \liminf_{\varepsilon \to 0} \int_{U \times \mathbb D_{\rho(\varepsilon)}} \sigma_2(DS_\varepsilon(\Phi(y,z)))^2 J_{\Phi}(y,z) dy dz \\
    &= \liminf_{\varepsilon \to 0} \int_U  \left( \int_{\mathbb D_{\rho(\varepsilon)}} \sigma_2(DS_\varepsilon \circ \Phi_y)^2 dz \right) \sqrt{\det(D\phi(y)^T D\phi(y))} dy \\
    &\geq \pi s \int_U  \sqrt{\det(D\phi(y)^T D\phi(y))} dy = \pi s \, \mathcal H^{n-2}(\phi(U)).
\end{align*}
The claimed inequality for $P|_{\mathcal Z_s\cap B_1}$ then follows from the estimate in the proof of \Cref{prop:nonnegativity_P_varepsilon}, inequality \eqref{eq:gap}, and the distributional convergence \(P_\varepsilon\to P\).

To see \eqref{eq:intro_disk_lower_bound}, fix \(y\in U\) and write \(q=\phi(y)\). By \Cref{{cor: hhp form}}, the gradient has the following expansion in a suitable orthonormal basis:
\[
\nabla u(\Phi_y(z))
=c_q (s+1)\bigl(\Re(z^s), \Im(z^s),0,\ldots,0\bigr)
+O(|z|^{s+1}),
\]
where \(c_q > 0\).
Under blow-up at a point and after the appropriate normalization, a smooth function of finite vanishing order converges smoothly on compact subsets to the lowest nonzero homogeneous term of its Taylor series. Here, as $\rho \to 0$,
\[{
\rho^{-s}\nabla u(\Phi_y(\rho\zeta))
\longrightarrow
c_q (s+1)\bigl(\Re(\zeta^s), \Im(\zeta^s),0,\ldots,0\bigr).
}\]
Now, $S_\varepsilon = (\nabla u, \varepsilon)/\sqrt{|\nabla u|^2 + \varepsilon^2} = (\nabla u/\varepsilon, 1)/\sqrt{|\nabla u/\varepsilon|^2 + 1}$. This suggests setting 
\(z=\lambda(\varepsilon)\zeta\), where \(\lambda(\varepsilon)=\varepsilon^{1/s}((s+1)c_q)^{-1/s}\). Then \[
S_\varepsilon\bigl(\Phi_y(\lambda(\varepsilon)\zeta)\bigr)
\longrightarrow
\frac{\bigl(\Re(\zeta^s),\Im(\zeta^s),0,\ldots,0,1\bigr)}
     {\sqrt{1+|\zeta|^{2s}}}
=Q_s(\zeta)
\]
smoothly on compact subsets. Write \(Q_{s,\varepsilon}(\zeta)=S_\varepsilon(\Phi_y(\lambda(\varepsilon)\zeta))\). By the chain rule and the variational characterization of $\sigma_2$, 
\begin{align}
\sigma_2\bigl(DQ_{s,\varepsilon}(\zeta)\bigr)
\le \lambda(\varepsilon)\,
\sigma_2\bigl(DS_\varepsilon(\Phi_y(\lambda(\varepsilon)\zeta))\bigr).
\end{align}
Thus,
\begin{align*}
\liminf_{\varepsilon\to0}
\int_{\mathbb D_{\rho(\varepsilon)}}
  \sigma_2\bigl(DS_\varepsilon(\Phi_y(z))\bigr)^2\,dz
&=
\liminf_{\varepsilon\to0}
\int_{\mathbb D_{\rho(\varepsilon)/\lambda(\varepsilon)}}
  \lambda(\varepsilon)^2
  \sigma_2\bigl(DS_\varepsilon(\Phi_y(\lambda(\varepsilon)\zeta))\bigr)^2\,d\zeta\\
&\ge
\liminf_{\varepsilon\to0}
\int_{\mathbb D_{\rho(\varepsilon)/\lambda(\varepsilon)}}
  \sigma_2\bigl(DQ_{s,\varepsilon}(\zeta)\bigr)^2\,d\zeta\ge
\int_{\mathbb R^2}\sigma_2\bigl(DQ_s(\zeta)\bigr)^2\,d\zeta.
\end{align*}
The last inequality follows from Fatou’s lemma, since \(\rho(\varepsilon)/\lambda(\varepsilon)\to\infty\). The integral remaining on the right hand side was computed in \Cref{lem:model_calculation_singular_values} to be
\begin{align*}
    \int_{\mathbb R^2} \sigma_2(DQ_{s}(\zeta))^2\dd \zeta = \pi s.
\end{align*}
This concludes the proof of \Cref{thm:P_restricted_to_C_lower_bound}.
\end{proof}

\section{Computation of the restricted measure}
\label{sec:computation_restricted_measure}

\subsection{A motivating calculation}
Fix a critical point (at the origin, for simplicity) in an $(n-2)$-dimensional submanifold $Y\subset \mathcal{Z}_s$, that is, $u-u(0)$ vanishes to order $s+1$ at $0$. Our goal is to compute the density of the positive measure $P$ at $0$, which we will achieve by blowing up at the origin. Via the orthogonal decomposition, decompose $\mathbb{R}^n\approx T_0Y\oplus (T_0Y)^{\perp}$ and write for $x\in \mathbb{R}^n$ that $x=y+z$; then, blowing up in the $2$-dimensional normal plane (and using $\tilde{u}$ to denote the blowup), we can write by \Cref{cor: hhp form}
\[
|\nabla \tilde u(y,z)|=C(s+1)|z|^{s}.
\]
The positive measure $P$ in \cref{thm:main_Radon_measure} involves the logarithm of the gradient of the harmonic function, so we will want to study the function $sL$, where $L(z)=\log|z|$.

The Poisson extension is known to be (and can be easily seen to have the correct limit and be harmonic)
\begin{equation}\label{eq: poiss log}
L_t(z)=\log(t+\sqrt{t^2+|z|^2})
\end{equation}
As discussed in \Cref{sec:half_Laplacian}, the half-Laplacian is associated to the $t$-derivative of this extension to the upper half-space, and we compute
\[
\partial_t L_t(z)=(|z|^2+t^2)^{-1/2}.
\]
We can also compute its gradient:
\[
|\nabla L_t(z)|^2=\frac{|z|^2}{(|z|^2+t^2)(t+\sqrt{|z|^2+t^2})^2}
\]
We can integrate the difference of these over the plane and get a constant \textbf{independent of $t$}!
\[
\int_{\mathbb{R}^2}|(-\Delta)^{\frac12}L_t(z)|^2- |\nabla L_t(z)|^2\dd z=4\pi \log 2.
\]
In particular, we can send $t$ to $0$. Keeping track of things in the blowup argument ultimately leads to the conclusion that for any $\chi\in C_c^{\infty}(\mathbb{R}^n)$, we have
\[
\langle |(-\Delta)^{\frac12} L|^2-|\nabla L|^2,\chi\rangle =4\pi\log 2\int_{z=0} \chi \dd\mathcal{H}^{n-2}
\]
The dependence is quadratic in $s$, so for $sL$ replacing $L$, this would evaluate to $s^24\pi\log 2$. The other terms defining $P$ can be computed as well, with the $\Delta {(sL)}$ term leading to a factor of $2\pi s$ (this is related to the fact that $\log|z|$ is the fundamental solution of the Laplace equation in two dimensions) and the other terms not contributing to the density. This calculation is the reason we will get the quadratic weight in \cref{thm:main_quadratic}.

\subsection{Density of the restricted measure}
Due to the form of the blowup of $\log|\nabla u|$, we will find it useful to first study the function $\log|z|$ on the plane (really, this stands in for the logarithm of the distance from a fixed $(n-2)$-plane in $\R^n$) and its Poisson extension. As $\log|z|$ is not in any $L^p$ space, we will find it useful to consider a weighted $L^p$ space on \(\R^n\) via the finite measure $\gamma$, defined by
\[
\gamma(E)=\int_E \frac{\dd x}{(1+|x|)^{n+1}}.
\]
The following lemmas are elementary.
\begin{lemma}\label{lem: poiss form}
    Let $L(z)=\log|z|$ on $\mathbb{R}^2$. Then its Poisson extension to the upper half space is $L(t,z)=\log(t+\sqrt{t^2+|z|^2})$.
    The functions $L_t = L(t,\cdot)$ converge to $L$ in $L^2(\mathbb R^2,d\gamma)$ as \(t\to 0\).
\end{lemma}
\begin{proof}
    Since $\log|z|$ is integrable with respect to the Poisson kernel, the Poisson extension exists. It is straightforward to verify that $L(t,z)$ converges to $L(z)$ from above as $t\rightarrow 0$ and that $L(t,z)$ is harmonic. Since $L(t,z)$ has sublinear growth, it must be the Poisson extension of $L(z)$.

    The second claim follows from the dominated convergence theorem, since \(L_t-L\) decreases to zero as \(t\to0\) and, for \(0<t\le1\), it is bounded above by \(L_1-L\in L^2(\mathbb R^2,d\gamma)\).
\end{proof}

The weight chosen in the definition of $\gamma$ is especially convenient due to its similarity with the kernel of the half-Laplacian. The extension result of \Cref{lem:fourier_bilinear} carries over to $L^2(\mathbb R^n, {\dd\gamma})$.
\begin{lemma}
    The map $f \mapsto \mathcal B(f,f)$, initially defined on $C^\infty_c(\mathbb R^n)$, extends uniquely to a continuous map from $L^2(\mathbb R^n, {\dd\gamma})$ to $\mathcal D'(\mathbb R^n)$.
\end{lemma}
\begin{proof}
    Fix \(\chi\in C_c^\infty(\R^n)\), and choose a nonnegative function \(\beta\in C_c^\infty(\R^n)\) that is equal to one on a neighborhood of
\(\operatorname{supp}\chi\). For \(v\in C_c^\infty(\R^n)\), write
\(v_1=\beta v\) and \(v_2=(1-\beta)v\). Since \(v_2\) vanishes
near \(\operatorname{supp}\chi\), the singular integral formula
for the half-Laplacian gives
\[
   (-\Delta)^{\frac12}v_2(x)
   =-c_n\int_{\R^n}\frac{v_2(y)}{|x-y|^{n+1}}\dd y
\]
{for every \(x\in\operatorname{supp}\chi\). In what follows, we write \(L^2(d\gamma)\) for \(L^2(\mathbb R^n,d\gamma)\).}
This leads to the easy estimate (using that $\dd \gamma$ is a finite measure)
\begin{align}
   \sup_{x\in\operatorname{supp}\chi}
   \left(
      \bigl|(-\Delta)^{\frac12}v_2(x)\bigr|
      +\bigl|\nabla(-\Delta)^{\frac12}v_2(x)\bigr|
   \right)
   &\leq C_{n,\chi,\beta}
      \int_{\R^n}\frac{|v(y)|}{(1+|y|)^{n+1}}\,\dd y \notag\\&\leq C_{n,\chi,\beta}\|v\|_{L^2(d\gamma)}.\label{lem:eq:supv2}
\end{align}
On \(\operatorname{supp}\chi\), we have \(\nabla v=\nabla v_1\).
We substitute \(v=v_1+v_2\) into the term
\(\bigl[(-\Delta)^{\frac12}v\bigr]^2\) in $\langle \mathcal{B}({v, v}),\chi\rangle$
and expand the square. In the resulting cross term, we use
self-adjointness to move \((-\Delta)^{\frac12}\) from \(v_1\)
to the product \(\chi(-\Delta)^{\frac12}v_2\). This gives
\begin{equation}\label{eq:split-defect}
\begin{aligned}
   \langle\mathcal B(v,v),\chi\rangle
   =\langle\mathcal B({v_1},v_1),\chi\rangle
     +2\left\langle v_1,(-\Delta)^{\frac12}
          \bigl(\chi(-\Delta)^{\frac12}v_2\bigr)\right\rangle+\int_{\R^n}\chi
           \bigl[(-\Delta)^{\frac12}v_2\bigr]^2\dd x.
\end{aligned}
\end{equation}
We estimate the three terms in \eqref{eq:split-defect} separately.
For the first term, notice that $v_1\in L^2(\mathbb{R}^n)$ and $\norm{v_1}_{L^2(\mathbb{R}^n)}\le C_{n,\chi}\Vert v_1\Vert_{L^2(d\gamma)}$, by construction, and so Lemma \ref{lem:fourier_bilinear} gives
\[
   |\langle\mathcal B({v_1},v_1),\chi\rangle|\leq C_{n, \chi}\|v_1\|_{L^2(d \gamma)}^2.
\]
For the mixed term, write \(g=(-\Delta)^{\frac12}v_2\).
By the Plancherel identity and \eqref{lem:eq:supv2}, we have
\[
\begin{aligned}
   \|(-\Delta)^{\frac12}(\chi g)\|_2
   &=\|\nabla(\chi g)\|_2\\
   &\leq \|\nabla\chi\|_2
          \sup_{x\in\operatorname{supp}\chi}|g(x)|
       +\|\chi\|_2
          \sup_{x\in\operatorname{supp}\chi}|\nabla g(x)|\\
   &\leq C_{n,\chi,\beta}\|v\|_{L^2(d\gamma)}.
\end{aligned}
\]
Thus, we obtain by
the Cauchy--Schwarz inequality
\begin{equation}\label{lem:eq:term2}
   \bigl|\langle v_1,(-\Delta)^{\frac12}(\chi g)\rangle\bigr|
   \leq \|v_1\|_2\,\|(-\Delta)^{\frac12}(\chi g)\|_2
   \leq C_{n,\chi,\beta}\|v\|_{L^2(d\gamma)}^2.
\end{equation}

For the last term, by \eqref{lem:eq:supv2} we have
\begin{equation}\label{lem:eq:term3}
   \left|\int_{\R^n}\chi g^2\dd x\right|
   \leq \|\chi\|_{L^1(\R^n)}
        \sup_{x\in\operatorname{supp}\chi}|g(x)|^2
   \leq C_{n,\chi,\beta}\|v\|_{L^2(d\gamma)}^2.
\end{equation}
With all the summands bounded, we deduce
\begin{equation}\label{lem:eq:dvchi}
   |\langle\mathcal B(v,v),\chi\rangle|
   \leq C_{n,\chi,\beta}\|v\|_{L^2(d\gamma)}^2.
\end{equation}

Since bounded quadratic forms are continuous and since \(C_c^\infty(\R^n)\) is dense in \(L^2(d\gamma)\),
the map \(v\mapsto\langle \mathcal B(v,v),\chi\rangle\) extends uniquely and
continuously to \(L^2(d\gamma)\). 

To see that {\eqref{eq: bilin form def} also holds for smooth \(v\in L^2(d\gamma)\),} choose smooth cutoffs
\(0\leq\rho_k\leq1\) supported in \(B_{2k}\) and equal to one
on \(B_k\). Set \(v_k=\rho_k v\). Then \(v_k\to v\) in
\(L^2(d\gamma)\) by the dominated convergence theorem. For all sufficiently
large \(k\), we have \(\operatorname{supp}\beta\subset B_k\), so
\((1-\beta)(v_k-v)=v_k-v\). Applying \eqref{lem:eq:supv2} with
\(v_k-v\) in place of \(v\), we obtain
\[
   \sup_{x\in\operatorname{supp}\chi}
   \bigl|(-\Delta)^{\frac12}v_k(x)-(-\Delta)^{\frac12}v(x)\bigr|
   \leq C_{n,\chi,\beta}\|v_k-v\|_{L^2(d\gamma)}
   \longrightarrow 0.
\]
Since \(\nabla v_k=\nabla v\) on \(\operatorname{supp}\chi\) for
all sufficiently large \(k\), the integral in \eqref{eq: bilin form def}
for \(v_k\) converges to the corresponding integral for \(v\).
By continuity of the extension, its limit is \(\langle \mathcal B(v,v),\chi\rangle\).
\end{proof}

Once we have these lemmas, we can compute $\lim_{t\rightarrow 0}\langle\mathcal{B}(L_t,L_t),\chi\rangle$ and use the following lemma to carry out the blow up argument. 

\begin{lemma}\label{lem:log-gradient-profile}
Let \(f\) be as in \cref{thm:main_Radon_measure}. Fix an integer \(s\geq1\), one of the submanifolds
\(Y\subset\Z_s\) from Proposition \ref{prop: stratification}, and
a smooth point \(p\in Y\cap {B_1}\). Let \(\Pi=T_pY\), regarded as a linear subspace of \(\R^n\). Then there exists a constant $a(p)>0$ such that
\begin{equation}\label{eq:log-blowup}
   \lim_{r\to 0}
   \int_{\R^n}
      \bigl|f(p+rx)-s\log r-\log a(p)-s\log\operatorname{dist}(x,\Pi)\bigr|^2
      \,\dd\gamma(x)=0.
\end{equation}
\end{lemma}

\begin{proof}
    Let \(P_p\) be the leading term in the Taylor expansion of
\(u-u(p)\) at \(p\). Choose an orthonormal basis \(\nu_1,\nu_2\) of \(\Pi^\perp\).
For \(x\in\R^n\), write \(z=(x\cdot\nu_1)+i(x\cdot\nu_2)\).
By Corollary \ref{cor: hhp form}, we have
\(P_p(x)=\operatorname{Re}(c_p z^{s+1})\).
Since \(|z|=\operatorname{dist}(x,\Pi)\), it follows that
\begin{equation}\label{lem:eq:abspp}
   |\nabla P_p(x)|=a(p)\operatorname{dist}(x,\Pi)^s,
\end{equation}
where $a(p)=(s+1)|c_p|$; note that this constant varies continuously in the parameter $p\in Y$. For each fixed \(x\notin\Pi\), by Taylor expansion at \(p\), we have
\begin{equation}\label{lem:eq:limutop}
   r^{-s}\nabla u(p+rx)\longrightarrow\nabla P_p(x)
   \qquad\text{as }r\to 0.
\end{equation}
Denote 
\begin{equation}\label{eq: additive term}
    b_r=s\log r+\log a(p).
\end{equation} 
Since \(|\nabla P_p(x)|>0\) and \(\chi=1\) near \(p\), by \eqref{lem:eq:abspp} and \eqref{lem:eq:limutop} we have
\begin{equation}\label{lem:eq:converf}
   f(p+rx)-b_r
   \longrightarrow s\log\operatorname{dist}(x,\Pi)\qquad\text{as }r\to 0.
\end{equation}
Thus the convergence holds almost everywhere in \(\R^n\).

To prove convergence in \(L^2(d\gamma)\), we will estimate
\(f\) in normal coordinates near \(p\). Choose a local
parametrization \(b\mapsto q(b)\) of \(Y\) with \(q(0)=p\),
where \(b\) varies near \(0\) in \(\R^{n-2}\). Working locally in a tubular neighborhood of a portion of $Y$, we can find a smooth function $\iota$ satisfying $\iota(\cdot,0)=0$, {and \(|\iota(b, w)|=|w|\)}, and write
\[
   \Phi(b,w)=q(b)+\iota(b,w),
   \qquad w\in\R^2.
\]
By Taylor expanding in the normal variable $w$ at \(q(b)\), we deduce
\[
   |\nabla u(\Phi(b,w))|
   =a(q(b))|w|^s+O(|w|^{s+1})
   \qquad\text{as }w\to0,
\]
uniformly for \(b\) near \(0\), since the derivatives of \(u\)
of order \(s+2\) are bounded near \(p\). Dividing by \(|w|^s\)
and using continuity to deduce that \(a(q(b))\) converges to \(a(p)>0\) as \(b\to0\), we obtain
\begin{equation}\label{lem:eq:gradudiver}
   \frac{a(p)}{2}
   \leq \frac{|\nabla u(\Phi(b,w))|}{|w|^s}
   \leq 2a(p)
\end{equation}
for \((b,w)\) sufficiently close to \((0,0)\) with \(w\neq0\). Taking
logarithms in \eqref{lem:eq:gradudiver} we have
\begin{equation}\label{eq:normal-log-comparison}
   \bigl|f(\Phi(b,w))-s\log|w|\bigr|\leq |\log a(p)|+\log2
\end{equation}
for all such \((b,w)\).

Choose \(\delta>0\) small enough so that the closed ball
\(\overline{B_\delta(p)}\subset\R^n\) lies in the image of
the normal coordinate map \(\Phi\), and \eqref{lem:eq:gradudiver} holds there. For
\(|x|<\delta/r\), we have \(p+rx\in B_\delta(p)\). Define
\(\xi\in\R^{n-2}\) and \(z\in\R^2\) by
\[
   (r\xi,rz)=\Phi^{-1}(p+rx),
   \qquad\text{so that}\qquad
   p+rx=\Phi(r\xi,rz).
\]
Recalling that \(b_r=s\log r+\log a(p)\), for \(z\neq0\) we have
\[
   f(p+rx)-b_r-s\log|z|
   =\log\left(
      \frac{|\nabla u(\Phi(r\xi,rz))|}{a(p)|rz|^s}
   \right).
\]
By \eqref{lem:eq:gradudiver}, the ratio on the right lies between \(\frac12\) and \(2\). Hence, using $1_{E}$ to denote the indicator function of a set, we have that
\begin{equation}\label{lem:eq:fminusb}
   |f(p+rx)-b_r|1_{B_{\delta/r}}(x)
   \leq \log 2+s\bigl|\log|z|\bigr|.
\end{equation}
We now have that the function $[f(p+rx)-b_r]1_{B_{\delta/r}}(x)$ converges pointwise almost everywhere to $s\log\operatorname{dist}(x,\Pi)$ as $r\rightarrow 0$. 
{By \eqref{lem:eq:fminusb} and the uniformly bi-Lipschitz change of variables \(x=(\Phi(r\xi,rz)-p)/r\), the truncated functions are uniformly bounded in \(L^3(\mathbb R^n,d\gamma)\), since \(\log|z|\in L^3(\mathbb R^n,d\gamma(\xi,z))\). Thus they converge in \(L^2(\R^n, d\gamma)\) by Vitali’s theorem. Finally, changing variables \(y=p+rx\), we obtain
\[
\int_{|x|\ge\delta/r}|f(p+rx)-b_r|^2\,d\gamma(x)
\le C_{n,\delta}\,r\bigl(\|f\|_{L^2(\mathbb R^n)}^2+|b_r|^2\bigr)\to0\qquad \text{as } r\to0,
\]
since \(b_r=s\log r+\log a(p)\). This completes the proof.}
\end{proof}

\begin{proposition}\label{prop: blowup for distribution}
    Let $f,s,p,Y,\Pi$ be given as in \Cref{lem:log-gradient-profile}, and set
\(L(x)=\log\operatorname{dist}(x,\Pi)\).
Then, for every real-valued function \(\psi\in C_c^\infty(\R^n)\),
\[
   \lim_{r\to0}r^{-(n-2)}
   \left\langle\mathcal B(f,f)-\Delta f,\,
      \psi\left(\frac{\cdot-p}{r}\right)\right\rangle
   =\kappa_s\int_\Pi\psi\,\dd\HH^{n-2},
\]
where 
\(\kappa_s=4\pi(\log2)s^2-2\pi s.\) Here \(\langle T,\phi\rangle\) denotes the action of the
distribution \(T\) on the test function \(\phi\).
\end{proposition}

\begin{proof}
    For \(r>0\), set \(f_{p,r}(x)=f(p+rx)\). Then, for every real-valued function
\(\psi\in C_c^\infty(\R^n)\), we have
\begin{equation}\label{eq:scaling-defect}
   r^{-(n-2)}
   \langle \mathcal B(f,f),\psi((\cdot-p)/r)\rangle
   =\langle\mathcal B(f_{p,r},f_{p,r}),\psi\rangle.
\end{equation}
To prove this identity, first suppose that \(f\in C_c^\infty(\R^n)\).
The chain rule and the singular integral formula for the
half-Laplacian give
\[
   \nabla f_{p,r}(x)=r\,\nabla f(p+rx),
   \qquad
   (-\Delta)^{\frac12}f_{p,r}(x)
   =r\,\bigl[(-\Delta)^{\frac12}f\bigr](p+rx).
\]
Substituting these formulas and changing
variables from \(x\) to \(y=p+rx\), we obtain
\[
   \langle\mathcal B({f_{p,r}},f_{p,r}),\psi\rangle
   =r^{2-n}\int_{\R^n}\psi\left(\frac{y-p}{r}\right)
      \left(\bigl|(-\Delta)^{\frac12}f(y)\bigr|^2
            -|\nabla f(y)|^2\right)\dd y,
\]
which proves \eqref{eq:scaling-defect} for \(f\in C_c^\infty(\R^n)\). To extend this to \(f\in L^2(\mathbb R^n, d\gamma)\), choose \(f_k\in C_c^\infty(\R^n)\)
converging to \(f\) in \(L^2(\R^n, d\gamma)\) and use continuity.

Now, denote $v_r(x)=f_{p,r}(x)-b_r$, with $b_r$ as in \eqref{eq: additive term}. By Lemma \ref{lem:log-gradient-profile}, we have that $v_r$ converges to $sL$ in \(L^2(\R^n, d\gamma)\), where $L(x)=\operatorname{\log dist}(x,\Pi)$. Hence, for every $\psi\in C^{\infty}_0(\R^n)$, we have 
\[
\lim_{r\rightarrow 0}\langle \mathcal{B}(v_r,v_r),\psi\rangle=\langle \mathcal{B}(sL,sL),\psi\rangle=s^2\langle \mathcal{B}(L,L),\psi\rangle.
\]
We claim that $\mathcal{B}(L,L)=4\pi\log(2) \mathcal{H}^{n-2}|_{\Pi}$. We study $\mathcal{B}(L_t,L_t)$ instead, making use of \Cref{lem: poiss form}.
\[
\langle \mathcal{B}(L,L),\psi\rangle=\lim_{t\rightarrow 0}\langle \mathcal B(L_t,L_t),\psi\rangle=\lim_{t\rightarrow 0}\int_{\mathbb{R}^n}(|\partial_tL_t(x)|^2-|\nabla L_t(x)|^2)\psi(x)\dd x.
\]
Let $x=(y,z)\in \Pi\oplus \Pi^{\perp}$ so that $L(x)=\log|z|$. By direct calculation, one can verify using \eqref{eq: poiss log} that
\[
|\partial_tL_t(x)|^2-|\nabla L_t(x)|^2=\frac{2t}{(|z|^2+t^2)(t+\sqrt{|z|^2+t^2})}
\]
Thus, we compute in a translate of the normal plane $\{y\}\times \Pi^\perp$, making use of the change of variables $z=tw$ and polar coordinates
\begin{align*}
    {\lim_{t\to 0}\int_{\Pi^{\perp}}\mathcal{B}(L_t,L_t)(y+z)\psi(y+z)\dd z}&= \lim_{t\rightarrow 0}\int_{\R^2} \frac{2t^3 \psi(y+tw)\dd w}{(t^2|w|^2+t^2)(t+\sqrt{t^2|w|^2+t^2})} \\
    &=2\lim_{t\rightarrow 0}\int_{\R^2} \frac{ \psi(y+tw)\dd w}{(|w|^2+1)(1+\sqrt{|w|^2+1})} \\
    &=4\pi\psi(y)\int_{0}^{\infty}\frac{r\dd r}{(r^2+1)(1+\sqrt{r^2+1})}
    \\ &=4\pi\psi(y)\left[ -\log\left(1+(r^2+1)^{-1/2}\right) \right]_{r=0}^{r=\infty}=4\pi\log(2)\psi(y).
\end{align*}
 This is only the calculation for a fixed $2$-dimensional slice of $\mathbb{R}^n$, but we may integrate this in $y$ using Fubini's theorem {and dominated convergence theorem} to deduce
 \[
 \langle \mathcal{B}(L,L),\psi\rangle=4\pi\log(2)\int_{\Pi}\psi\dd \mathcal{H}^{n-2}.
 \]
It remains to estimate the term
\[
\lim_{r\rightarrow 0}r^{-(n-2)}\left\langle\Delta f,\,
      \psi\left(\frac{\cdot-p}{r}\right)\right\rangle.
\]
 A straightforward change of variables reveals that
 \[
\lim_{r\rightarrow 0}r^{-(n-2)}\left\langle\Delta f,\,
      \psi\left(\frac{\cdot-p}{r}\right)\right\rangle=\lim_{r\rightarrow 0}\langle \Delta v_r,\psi\rangle=s\langle \Delta L,\psi\rangle.
\]
Since the logarithm is the fundamental solution of the Laplace equation in 2 dimensions, we deduce that
\[
\lim_{r\rightarrow 0}r^{-(n-2)}\left\langle\Delta f,\,
      \psi\left(\frac{\cdot-p}{r}\right)\right\rangle=2\pi s\int_{\Pi} \psi\dd\mathcal{H}^{n-2}.
\]
This completes the proof.
\end{proof}

\begin{proof}[Proof of \Cref{thm:P_restricted_to_C}]
 Fix $s\ge 1$, and let $Y\subset \mathcal{Z}_s$ be a submanifold in the stratification, with $p\in Y{\cap B_1}$ a smooth point of that submanifold (the singular points have $\mathcal{H}^{n-2}$-measure $0$). {Set \(\Pi=T_pY.\)} We will compute the density of $P|_{\tilde{\mathcal{Z}}_s}$, where $\tilde{\mathcal Z}_s$ denotes the smooth points. For any test function $\psi\in C^{\infty}_c(\R^n)$, we will again denote $\psi_{p,r}(x)=\psi((x-p)/r)$. We have the trivial observation that for any constant $C>0$, then
\[
\lim_{r\rightarrow 0} r^{-(n-2)}\int_{\R^n}C\psi_{p,r}(x)\dd x=0
\]
It is also not hard to verify that
\[
\lim_{r\rightarrow 0} r^{-(n-2)}\int_{\R^n}(-\Delta)^{\frac12}f(x)\psi_{p,r}(x)\dd x=\lim_{r\rightarrow 0} r\int_{\R^n} f(p+rx)(-\Delta)^{\frac12}\psi(x)\dd x=0.
\]
Indeed, the last equality holds since, we can write $f(p+rx)=(f(p+rx)-b_r)+b_r$. The second term vanishes since $r\log r$ goes to $0$ as $r$ goes to $0$, and the first term is bounded in $L^2(\mathbb R^n, d\gamma)$, allowing us to easily see that the entire expression must converge to $0$.

Thus, by \cref{prop: blowup for distribution}, it follows that
\[
\lim_{r\rightarrow 0} r^{-(n-2)}\langle P,\psi((\cdot-p)/r)\rangle=\kappa_s \int_{\Pi} \psi \dd \mathcal{H}^{n-2}.
\]
{Since \(P\) is nonnegative on \(B_{5/4}\) and \(\mathcal H^{n-2}(\Pi\cap\partial B_1)=0\), approximating \(\mathbf 1_{B_1}\) from above and below gives}
\[
\lim_{r\rightarrow 0} \frac{P(B_r(p))}{r^{n-2}}=\kappa_s\omega_{n-2},
\]
where $\omega_{n-2}$ denotes the volume of the unit ball in $\R^{n-2}$. We can do the same calculation with the measure $\mu_Y:=\mathcal{H}^{n-2}|_{Y\cap B_1}$ (making use of the fact that \(Y\) is an $(n-2)$-dimensional smooth manifold) to deduce that $P|_{Y\cap B_1}$ is absolutely continuous with respect to $\mu_Y$, and its Radon-Nikodym derivative satisfies
\[
\frac{d P|_{{Y\cap B_1}}}{d\mu_Y}=\kappa_s.
\]
{Since \(\widetilde{\mathcal Z}_s\cap B_1\) is covered by countably many such patches $Y$,} this completes the proof.
\end{proof}

\begin{proof}[Proof of \cref{thm:main_quadratic}]
    Let $\chi\in C_c^{\infty}(B_{7/4})$ be a nonnegative function satisfying $0\le\chi\le 1$ and $\chi= 1$ on $B_{3/2}$, and let $f=\chi\log|\nabla u|$. We may normalize $u$ so that $\norm{\nabla u}_{L^{\infty}(B_2)}=1$. By Theorem 1.5, this gives rise to the measure $P$ defined in \eqref{eq:intro_definition_P_rigorous} satisfying $P(B_1)\le\tilde{C}(1+\mathcal{N})^2$. On the other hand, we have by \cref{thm:P_restricted_to_C} that
    \[
    \int_{\C(u)\cap B_{1}}\O(u)^2 \dd\HH^{n-2}
 \leq \int_{\mathcal{C}(u)\cap B_1}(4\pi\log(2)\O(u)^2-2\pi \mathcal{O}(u))\dd \mathcal{H}^{n-2}\le P(\mathcal{C}(u)\cap B_1)
    \]
    {Under the normalization \(\sup_{B_2}|\nabla u|=1\), suppose \(p\in B_1\) is a critical point. For every unit vector \(e\), the nonnegative harmonic function \(1-\partial_eu\) equals \(1\) at \(p\). By the Harnack inequality, we have \(1-\partial_eu\ge c_n>0\) throughout \(B_1\). Thus \(\sup_{B_1}|\nabla u|\le 1-c_n\), and this yields \(\mathcal N\ge-\log(1-c_n)>0\). Hence \(\mathcal C(u)\cap B_1=\varnothing\) whenever \(\mathcal N\) is sufficiently small.} The theorem then follows immediately. 
\end{proof}

\section{Extension to real-analytic metrics}
\label{sec:real_analytic}

The preceding arguments extend to harmonic functions with
respect to real-analytic metrics. The only step
that requires analyticity is the application of the Hopf
lemma in \Cref{l:HL1}.

\begin{theorem}
\label{thm:real_analytic}
There exist dimensional constants $\eta_n,C_n>0$ such
that the following holds. Let $g$ be a Riemannian metric
on $B_4$ admitting a holomorphic extension to
$B_4^{\mathbb C}\subset\mathbb C^n$, with
\begin{align*}
    \sup_{B_4^{\mathbb C}}|g-I|\leq\eta_n.
\end{align*}
Then every non-constant solution of $\Delta_g u=0$
in $B_2$ satisfies
\begin{align*}
    \int_{\mathcal C(u)\cap B_1}
    \mathcal O(u)^2\,d\mathcal H^{n-2}
    \leq C_n\N^2,
\end{align*}
where $\N$ is the doubling index of $|\nabla_g u|_g$.
\end{theorem}

We outline the proof, first discussing the ingredients
that remain valid for smooth metrics. Write $a=g^{-1}$,
$V=a^{1/2}\nabla u$, and normalize $\sup_{B_2}|V|=1$.
As before, set
\begin{align*}
    W_\varepsilon=(V,\varepsilon),\qquad
    S_\varepsilon=W_\varepsilon/|W_\varepsilon|,\qquad
    f_\varepsilon=\chi\log|W_\varepsilon|.
\end{align*}
The Remez inequality for gradients gives
\begin{align*}
    \|f_\varepsilon\|_{L^p(\mathbb R^n)}
    \leq C_p(1+\N)
\end{align*}
uniformly in $\varepsilon$, without any analyticity
assumption.

The appropriate replacement for the half-Laplacian is the operator
\begin{align*}
    T=\operatorname{Op}(p),\qquad
    p(x,\xi)=\sqrt{a^{ij}(x)\xi_i\xi_j},
\end{align*}
in the Kohn--Nirenberg quantization, after a smooth
uniformly elliptic extension of $a$ to $\mathbb R^n$.
With $f=\chi\log|V|$ and $A=C(1+\N)$, we define
\begin{align*}
    B_g(f,f)&=|Tf|^2-|\nabla_g f|_g^2,\\
    P&=A^2-2ATf+B_g(f,f)-\Delta_g f.
\end{align*}
The cancellation underlying Lemma~3.5 persists:
the operator
\begin{align*}
    T^*\phi T+\partial_i(\phi a^{ij}\partial_j)
\end{align*}
has order zero, since both its principal and
first-order symbols cancel. The latter cancellation
follows from
\begin{align*}
    p\,\partial_{\xi_j}p=a^{jk}\xi_k.
\end{align*}
Consequently, $B_g$ extends continuously to $L^2$
with values in distributions, and
\begin{align*}
    |\langle P,\phi\rangle|
    \leq C_\phi(1+\N)^2.
\end{align*}

Adapting the proofs of Section 5 and 6 to the variable-coefficient case is straightforward, since they are based on blow-up arguments. We obtain
\begin{align*}
    P|_{\tilde{\mathcal Z}_s{\cap B_1}} = (4\pi\log(2)s^2-2\pi s)
    d\mathcal H^{n-2}_d|_{\tilde{\mathcal Z}_s{\cap B_1}},
\end{align*}
as in the Euclidean case, where now the Hausdorff measure is defined with respect to the distance $d$ induced by $g$.

What remains is the positivity of $P$.
The Weitzenb\"ock formula for $du$ gives
\begin{align*}
    \Delta_g f_\varepsilon
    +|\nabla_g f_\varepsilon|_g^2
    &=
    \|DS_\varepsilon a^{1/2}\|_{\mathrm{HS}}^2
    +E_\varepsilon,\\
    |E_\varepsilon|
    &\leq C\bigl(1+
    \|DS_\varepsilon a^{1/2}\|_{\mathrm{HS}}\bigr)
\end{align*}
where $\chi\equiv1$. This identity also requires
only smoothness of the metric.

It is at this point that analyticity enters.
Analytic elliptic regularity provides uniformly
bounded holomorphic extensions along complexified
geodesics, allowing us to apply \Cref{l:HL1} in the
directions $a^{1/2}(x)\theta$. Up to an error term of order zero, 
a characterization of $T$ as an average of one-dimensional half-Laplacian along lines similar to \eqref{eq:half_Laplacian_spherical_average} still holds. Averaging along geodesics through a point $x \in B_{\nnradius}$ in directions $a^{\frac12} \theta$, $\theta \in \mathbb S^{n-1}$ and absorbing error terms as in the proof of \Cref{cor:half_Laplacian_estimate} yields
\begin{align*}
    -Tf_\varepsilon
    \geq \m(DS_\varepsilon a^{1/2})-C(1+\N).
\end{align*}
After choosing $C_n$ large enough, we obtain the nonnegativity of $P_\varepsilon$
and hence of $P$. Combining the mass bound
\begin{align*}
    P(B_1)\leq C_n(1+\N)^2
\end{align*}
with the density computation above gives the
desired estimate with $(1+\N)^2$ on the right-hand
side. For $\eta_n$ sufficiently small, a compactness
argument and the maximum principle for the limiting
Euclidean harmonic gradient show that $\N$ is
bounded away from zero whenever
$\mathcal C(u)\cap B_1\neq\varnothing$.
This proves the real-analytic version of \Cref{thm:main_quadratic}.

\subsection{Arbitrary real analytic metrics.} For a real-analytic metric without the assumption of holomorphic extension to a large ball in complex space, a version of \Cref{thm:real_analytic} still holds, although the constant now depends on the extension radius. To see this, it suffices to observe that a linear coordinate transform and rescaling to sufficiently small scales bring the metric into the setting of \Cref{thm:real_analytic}. A covering argument and standard doubling comparisons
then yield
\begin{align*}
    \int_{\mathcal C(u)\cap B_1}
    \mathcal O(u)^2\,d\mathcal H^{n-2}
    \leq C_g(1+\N)^2.
\end{align*}
Moreover, on sufficiently small scales depending on $g$,
\begin{align*}
    \int_{\mathcal C(u)\cap B(p,r)}
    \mathcal O(u)^2\,d\mathcal H^{n-2}
    \leq C_n r^{n-2}\N^2,
\end{align*}
where $\N$ is computed with respect to
$B(p,r)$ and $B(p,2r)$.

We emphasize that the logarithmic integrability
estimates, the distributional bounds on $P$, and
the local density computation all survive in the
smooth setting. The missing ingredient is precisely
the positivity of $P$.

\bibliographystyle{amsplain}
\bibliography{bib}

\end{document}